\documentclass[11pt]{article}
\usepackage[T1]{fontenc}
\usepackage{lmodern,amsmath,amsthm,amssymb}
\usepackage[hmargin=1.08in,vmargin=1in]{geometry}
\usepackage[hidelinks,pdfusetitle]{hyperref}
\ifdefined\pdftrailerid\pdftrailerid{}\fi
\newtheorem{theorem}{Theorem}
\newtheorem{lemma}[theorem]{Lemma}
\newtheorem{corollary}[theorem]{Corollary}
\newtheorem*{strictrecovery}{Recovery lemma}
\newcommand{\R}{\mathbb R}
\newcommand{\Z}{\mathbb Z}
\newcommand{\id}{\mathrm{id}}
\newcommand{\E}{\mathsf E}
\DeclareMathOperator{\dist}{dist}
\title{Attainable limits for polynomial-like iterative equations with coalescing equal-modulus roots}
\author{Yueqiang Zhao\\[3pt]
\small School of Mathematics and Statistics, Xinyang Normal University\\
\small Xinyang, P.R. China\\
\small \texttt{yueqiangzhao@163.com}}
\date{6 December 2026}
\hypersetup{pdfauthor={Yueqiang Zhao}}
\begin{document}
\maketitle
\begin{abstract}
Which solutions of a polynomial-like iterative equation survive a collision of its characteristic roots? We consider the roots $r,re^{\pm ik\theta}$ with $r>1$ and $k$ in a finite primitive set $K$, and seek locally uniform limits of continuous solutions along a prescribed sequence $\theta\to0$. The possible maximal degrees of the normalized orbit polynomials are exactly the even integers through the maximal contact order of a nonnegative trigonometric polynomial with frequencies in $\{0\}\cup(\pm K)$. At full contact, attainability is equivalent to a derivative sign condition at each zero of the extremal polynomial. Below full contact, a derivative can be negative at one zero while the endpoint remains attainable. For spectra obtained by adjoining one harmonic to a dilated full-contact spectrum, we give explicit hypotheses under which all such compensations are characterized by inequalities involving at most three zeros. These conditions distinguish attainable classes even with both the limiting equation and the angle sequence fixed.
\end{abstract}
\section{Introduction}
The characteristic roots of a polynomial-like iterative equation determine the linear recurrences satisfied by its orbits. When the roots coalesce, a locally uniform limit of solutions must satisfy the limiting equation. We investigate the converse for a family of equations whose characteristic roots have the same modulus.

For a polynomial $P(z)=\sum_k p_kz^k$ and a continuous map
$f:\R\to\R$, write $P[f]=\sum_k p_k f^{\circ k}$, where
$f^{\circ k}$ is the $k$th iterate and $f^{\circ0}=\id$.
Fix $r>1$ and a nonempty finite set $K\subset\Z_{>0}$ with
$\gcd K=1$, and put $d=|K|$. We consider the equations associated with
\[
 P_{\theta,K}(z)=(z-r)\prod_{k\in K}
             (z^2-2r\cos(k\theta)z+r^2),
 \qquad P_0(z)=(z-r)^{2d+1}.
\]
Given a prescribed sequence of positive angles $\theta_j\to0$, we ask
which solutions of $P_0[f]=0$ are limits, uniformly on compact intervals,
of continuous real-line solutions of $P_{\theta_j,K}[f_j]=0$.
A solution of the limiting equation is called an \emph{endpoint}; it is \emph{attainable} if it is obtained as a limit along the entire prescribed sequence.

As shown in Section~\ref{nec}, the maps at sufficiently small angles,
including zero, are increasing homeomorphisms fixing zero. For an endpoint,
$r^{-n}f^{\circ n}(x)$ is a polynomial in the integer time $n$ of degree
at most $2d$. Its largest degree over $x\ne0$ is called the
\emph{maximal orbit degree}; it is even, and degree zero gives the dilation.
The spectra $\{1,2\}$ and $\{2,3\}$ give the same limiting polynomial
$(z-r)^5$, but only the former admits attainable endpoints of maximal
orbit degree four (Corollary~\ref{fiveT}). Hence the limiting equation does not determine the attainable class. Even with the spectrum fixed, the class can depend on the angle sequence: for
$K=\{1,3,4,5,6,7,8\}$ the sequences
\[
             \theta_n=\frac{2\pi}{2n},\qquad
             \theta'_n=\frac{2\pi}{2n+1}
\]
give incomparable attainable classes, witnessed in both directions by
globally bi-Lipschitz endpoints. The distinction is not detected by
sampling near phase zero; it arises at phase $\pi$.

\subsection{Main results}
The relevant invariant of $K$ is a contact order in the space
\[
 \mathcal V_K=\operatorname{span}_{\R}\{1,\cos kt,\sin kt:k\in K\}.
\]
We regard its members as functions on the circle $\R/(2\pi\Z)$.
A \emph{profile} is a nonzero member of $\mathcal V_K$ that is
nonnegative on the circle and vanishes at zero. Let $2h(K)$ be the
largest possible order of its zero at the origin; we say that $K$
has full contact if $h(K)=d$. A profile is \emph{strict} if its only
zero on the circle is zero itself. We call any other zero a secondary
zero.
Theorem~\ref{contact} shows that on every prescribed sequence the
possible maximal orbit degrees are exactly
\[
                         0,2,\ldots,2h(K).
\]
Moreover, for each listed degree one endpoint works along all approaches
to zero. The possible degrees thus depend only on $K$, unlike the attainability of individual endpoints.

To describe that dependence, let $Q_{x,y}$, for $x<y$, denote the
polynomial determined by
\begin{equation}\label{secant}
 Q_{x,y}(n)=r^{-n}\bigl(f^{\circ n}(y)-f^{\circ n}(x)\bigr)
 \qquad(n\in\Z).
\end{equation}
We refer to $Q_{x,y}$ as a secant polynomial, although it represents a difference rather than a difference quotient. We use $n$ for integer iteration time, $s$ for its real extension and $t$ for phase modulo $2\pi$. Monotonicity of $f$ gives $Q_{x,y}(n)>0$ for every integer $n$.
Exact solutions before coalescence obey additional phase restrictions. Let
$S_\theta=\overline{\{n\theta\bmod2\pi:n\in\Z\}}$ be the closure of the
sampled phases on the circle, and put
$\Lambda_\theta=\{s\in\R:\theta s\bmod2\pi\in S_\theta\}$.
An angle ratio means $\theta/(2\pi)$. If it is irrational, $S_\theta$ is
the entire circle, so $\Lambda_\theta=\R$. For a reduced ratio $p/q$,
$S_\theta$ consists of the phases $2\pi k/q$; lifting these to the time
variable gives $\Lambda_\theta=p^{-1}\Z$. In particular, numerator one
permits only integer times, while numerator two also permits half-integers.
Let $D$ consist of limits of convergent sequences $s_i\in\Lambda_{\theta_{j_i}}$
with $j_i$ strictly increasing. Then
\begin{equation}\label{phases}
 D=\begin{cases}
 \R,&\text{infinitely many irrational ratios or unbounded reduced numerators},\\
 \displaystyle\bigcup_{p\in S}p^{-1}\Z,&\text{otherwise},
 \end{cases}
\end{equation}
where $S$ consists of the reduced numerators recurring infinitely often
in the second case. Every attainable endpoint satisfies the
\emph{origin test}
\begin{equation}\label{positivity}
                    Q_{x,y}(s)\ge0\qquad(x<y,\ s\in D).
\end{equation}

Here the origin refers to phase zero, not the spatial input $x=0$.
Theorem~\ref{dualcriterion} gives a criterion for the sufficiency
of this test. Fix $1\le e\le h(K)$. The origin test characterizes
attainability for all endpoints of degree at most $2e$ on every prescribed
sequence if and only if there exists a strict profile of order $2e$.
In fact, sufficiency for all such endpoints on a single sequence already
implies the existence of that profile. In its absence, one globally
bi-Lipschitz endpoint of degree $2e$ passes the test even on $\R$ but
cannot be attained along any sequence.

There is a further classification when the maximal contact order is
$2d$. In this case there is a unique profile normalized by
$H(t)=t^{2d}+O(t^{2d+2})$. For each zero $z$ of $H$ let $D_z$ consist
of limits of convergent sequences $s_i$ with $j_i$ strictly increasing and
$z+\theta_{j_i}s_i\bmod2\pi\in S_{\theta_{j_i}}$; thus $D_0=D$.
Theorem~\ref{multizero} shows that an endpoint is attainable if and
only if, for every zero $z$ of multiplicity $2l$ and every $x<y$,
\[
                    Q_{x,y}^{(2d-2l)}(s)\ge0\qquad(s\in D_z).
\]
The multiplicity determines the derivative order, while the zero location determines the limiting sample set. For rational zero positions and an
eventually rational path with bounded reduced numerators, these sets
are determined by finitely many recurring numerator--denominator
residue pairs (Corollary~\ref{residuesignature}). In the seven-frequency
example above, the normalized profile has a double zero at $\pi$.
The local sampling sets there are $\Z$ and $\Z+1/2$, respectively,
although both paths give $D=\Z$. The additional restriction therefore comes from the translated lattice at $\pi$.

Below full contact the conditions at distinct zeros can be coupled. Theorem~\ref{liftclassification} treats $K=gT\cup\{m\}$, where the extremal profile for $T$ has precisely two zeros, at zero and $\pi$. An explicit polygon condition on $g,m$ and $T$ ensures that adjoining the new frequency preserves the maximal contact order. If the order of the base profile is $j$ at zero and $2l$ at $\pi$, Lemma~\ref{liftcontact} gives $j-2l$ as the largest strict contact order for $K$. Thus $j-2l$ is the exact degree threshold for sufficiency of the origin test on every path. For a rational path with bounded reduced numerators, compute the minimum of the relevant secant derivative on each translated sampling lattice. The criterion requires certain weighted sums of two or three such values to be nonnegative. One minimum can be strictly negative. Corollary~\ref{twodistinctions} gives an infinite family where this occurs, and two spectra with the same limiting equation and incomparable attainable classes on a single fixed path.

For consecutive frequencies the profile $(1-\cos t)^d$ is strict, and inclusion of attainable classes is exactly reverse inclusion of their sets $D$ (Corollary~\ref{cor:phase-classes}).

We also consider recovery subject to a common slope interval
$[a,b]$, $0<a\le b<\infty$: every approximant must satisfy
$a(y-x)\le f_j(y)-f_j(x)\le b(y-x)$ for $x<y$. The corresponding
origin tests are
\begin{equation}\label{bounds}
 aQ_{x,y}(s)\le rQ_{x,y}(s+1)\le bQ_{x,y}(s)
                    \qquad(x<y,\ s\in D).
\end{equation}
Under the strict-profile hypothesis they suffice together with the
origin test. At full contact, the derivative tests must hold also for
$rQ_{x,y}(\cdot+1)-aQ_{x,y}$ and $bQ_{x,y}-rQ_{x,y}(\cdot+1)$.
Every allowed degree can be realized with any fixed $0<a<r<b$.
An interval excluding $r$ allows no recovery; equality at either end
of a feasible interval forces the dilation. Individual bi-Lipschitz
approximants need not have common slope bounds.

\subsection{The recovery argument}
A family of polynomial orbits must preserve the order between every two initial points. At angle $\theta$, interpolate a phase function $A\in\mathcal V_K$ from its values at $0,\theta,\ldots,2d\theta$. Let $C_\theta$ be the closed cone of node vectors for which $A\ge0$ on $S_\theta$, including the shifted comparisons if slopes are imposed. Write $v(Q)=(Q(0),\ldots,Q(2d))$. Theorem~\ref{conetest} gives the general criterion
\[
 f\text{ is attainable}\quad\Longleftrightarrow\quad
 \dist(v(Q_{x,y}),C_{\theta_j})\to0\quad\text{for every }x<y .
\]
The forward implication follows by convergence of finitely many iterates. For the converse, reparametrize a conjugacy to dilation so that the orbit coefficients on each fundamental interval are Lipschitz. Project their derivative vectors onto $C_\theta$ and integrate. Compactness in node space supplies the uniform control needed to obtain one exact solution at each angle. If $D=\R$, a positive smoothing of the sampled phases yields a fixed semialgebraic cone (Theorem~\ref{densephase}).

To identify the cone explicitly, we examine a rescaled phase polynomial near its zeros. At full contact the derivatives of a single profile span the phase space. For $K=gT\cup\{m\}$ there are also the sine and cosine coefficients of the added frequency. Positivity at the zeros bounds both coefficients after rescaling. Eliminating them gives the pair and triple inequalities of Theorem~\ref{liftclassification}.

\subsection{Relation to earlier work}
The characteristic method goes back to Nabeya \cite{Nabeya} and was
developed for second-order equations by Matkowski and Zhang
\cite[Lemmas~2--3 and Theorems~1, 6]{MZ}, including secant bounds,
reconstruction from initial data and repeated roots. Divisibility of
characteristic polynomials implies inclusion of solution sets
\cite[Theorem~1.1]{MZ98}\cite{MZlinear}. Yang and Zhang
\cite[Theorem~1 and Corollary in Section~3]{YZ} treat multiple roots;
their formula (3.16) gives the normalized polynomial representation
for a single nonzero root. They also reconstruct solutions for distinct
positive roots greater than one (Theorem~2) and prove order reduction
for even-order equations with a single positive root different from
one (Theorem~6(i)). See \cite{KCG} for the general theory. These results
concern the characteristic representation and solution classes of a
fixed equation. Here it is the preservation of order under coalescence
that must be understood.

Tabor and Tabor \cite[Theorems~1--4]{TT} prove uniqueness under
separation in modulus from a unique simple positive root; their
Theorem~4 proves continuous dependence on coefficients when all other
roots have larger modulus and the positive domain is invariant under
nearby dilations. Related order-reduction results are given by Zhang
and Zhang \cite[Theorem~1]{ZZ} and Draga and Morawiec
\cite[Theorem~3.3 and Corollary~3.4]{DM}. Zhang and Gong
\cite{ZhangGong} study cubic equations with real roots of distinct
moduli, none of modulus one. The strict separation in modulus used in the order-reduction results does not hold here. In particular, Problem~6.1 of \cite{DM} asks about eliminating nonreal roots when a real root has the same maximal modulus. The elementary cubic example in Section~\ref{generalintegration} shows why such an elimination cannot hold in general. Here the question is how these solution classes behave in the singular limit of equal-modulus equations.
Xu and Zhang \cite[Theorems~2.1--2.2 and 3.1--3.2]{XZ} obtain existence
and Hyers--Ulam stability under nonnegative iteration coefficients
with sum less than one and additional hypotheses; Zhang and Baker
\cite{ZB} study variable coefficients. Compact-open continuity of
iteration \cite{GVZoperators}, also proved directly below, gives the
forward limit implication but does not supply the required recovery.

Nonnegative trigonometric polynomials define supporting functionals of trigonometric moment curves \cite{Smilansky,BN,BLN}. The fixed-angle cones are closely related to Carath\'eodory orbitopes \cite[Theorem~5.2 and Corollaries~5.3--5.4]{SSS}. Lee \cite[Theorems~II.25--II.26]{Lee} identifies the maximal-contact candidate and obtains its nonnegativity as a necessary condition for local neighborliness. We use Lee's sign-changing example and the odd-frequency profiles of \cite[Lemma~7.2]{BLN} in Section~\ref{sec:consecutive-proof}. For a missing harmonic the binomial computation also has a classical binary Krawtchouk interpretation \cite[Example~2.3]{DG}\cite[(2.1)--(2.3)]{CS}. Here the additional issue is the singular change from phase coefficients to orbit data as the nodes coalesce. The smoothing kernel in Lemma~\ref{mesh} is classical \cite[Section~1.2.4]{Temlyakov}.

Throughout we keep $r,K$ and any prescribed slope interval fixed in
asymptotic estimates. We write $X\asymp Y$ for comparison by fixed
positive constants, $[s^i]q$ for a monomial coefficient, and
$q^{(0)}=q$, $q^{(i)}=0$ for $i>\deg q$. Phase is denoted by $t$ and
rescaled time by $s$, with $t=\theta s$ at zero and $t=z+\theta s$
at a phase $z$.

\section{Orbits and sampled phases}\label{nec}
In what follows write $P_\theta=P_{\theta,K}$ and assume $\max K\cdot\theta<\pi$ at positive angles. Let $(\E q)(s)=q(s+1)$ denote the unit time shift.

\subsection{The orbit representation}
The constant coefficient of \(P_\theta\) is nonzero. If \(f(x)=f(y)\), all positive iterates at \(x\) and \(y\) agree; subtracting the equations at these two points leaves the constant coefficient times \(x-y\). Thus \(f\) is injective. A continuous solution is therefore strictly monotone. It is onto because a finite limit at either end would give finite limits of every positive iterate at that end, contradicting the identity term. The recurrence therefore holds on every two-sided orbit.

The recurrence has nonzero leading and constant coefficients.
Thus any block of \(2d+1\) consecutive values determines
the sequence in both directions. For distinct roots the \(2d+1\) exponential solutions are independent by their node Vandermonde matrix. For the repeated root the \(2d+1\) solutions \(r^n n^j\), \(0\le j\le2d\), are independent by polynomial interpolation and satisfy the recurrence since \((\mathsf S-r)(r^n q(n))=r^{n+1}\Delta q(n)\), with \(\mathsf S\) the forward shift and \(\Delta q(n)=q(n+1)-q(n)\). Thus each family is a basis of the corresponding recurrence space. At zero angle there is a unique real polynomial $F_x$ of degree at most $2d$ such that
\[
 f^{\circ n}(x)=r^n F_x(n)\qquad(n\in\Z).
\]
At a positive angle with $\max K\cdot\theta<\pi$ there is instead a
unique $B_x\in\mathcal V_K$ such that $f^{\circ n}(x)=r^n B_x(n\theta)$.
In either representation the first $2d+1$ orbit values determine the coefficients. Since \(r>1\), all backward orbits tend to zero. Continuity and \(f(f^{\circ(-n)}(x))=f^{\circ(1-n)}(x)\) then imply \(f(0)=0\).

If $f$ were decreasing, the normalized orbit of \(x>0\) would have strictly opposite signs at even and odd integers. At zero angle an eventually one-signed polynomial cannot do this. For an irrational angle ratio the two parity classes of phases are both dense, forcing the trigonometric polynomial to be both nonnegative and nonpositive everywhere. For a rational ratio both classes are periodic, with the same mean: the average of each nonconstant exponential along a parity class is zero because \(e^{2ik\theta}\ne1\) for \(k\in K\cup(-K)\). Strict signs on the two classes would give means of opposite signs. Either case contradicts the sign alternation.

Since \(P_\theta(1)\ne0\), zero is the only fixed point. An increasing solution has \(f(x)>x\) on the positive ray and \(f(x)<x\) on the negative ray by backward convergence. Its forward orbit on the positive ray tends to infinity (otherwise its finite limit would be a positive fixed point); on the negative ray the reflected statement holds.

At zero angle, for $x\ne0$, the polynomial $F_x$ has the sign of $x$
at every integer. Hence it is either a nonzero constant or has even
degree and leading coefficient of the sign of $x$. Since $F_0=0$ and
$Q_{x,y}=F_y-F_x$, the maximal orbit degree also bounds every secant
degree; equality is attained for a secant having one endpoint zero.
If the maximal degree is zero, $F_x(n)=x$ for every $x,n$, giving
$f=r\id$.

\subsection{Interpolation as the angle tends to zero}
To compare phase functions with time polynomials as the angle tends to zero, define the Taylor basis to consist of the unique $V_i\in\mathcal V_K$, $0\le i\le2d$, whose Taylor coefficients of degrees $0,\ldots,2d$ agree with those of $t^i$, i.e. $V_i^{(a)}(0)=a!\,\mathbf1_{\{a=i\}}$ for $0\le a\le2d$. The derivative matrix of the complex exponential basis at zero is a Vandermonde matrix in the distinct imaginary frequencies. Real data give real functions by uniqueness, which also gives $V_0=1$ and $V_i(-t)=(-1)^iV_i(t)$. Put $\widehat V_i(s)=\theta^{-i}V_i(\theta s)$ (the angle is suppressed in the notation). At each fixed time $s$, $\widehat V_i(s)\to s^i$. The matrix
$(\widehat V_i(n))_{0\le n,i\le2d}$ therefore tends to the ordinary
polynomial Vandermonde matrix. Its inverse is uniformly bounded at small
positive angles: convergence of node vectors consequently implies convergence
of the coefficients in the scaled basis. We reserve $V_i$ for this basis; the transfer functions in
Section~\ref{sec:origin-sufficiency} need only match the Taylor
coefficients appropriate to the chosen orbit degree.

For a polynomial $q$ of degree at most $2d$, let
$v(q)=(q(0),\ldots,q(2d))$ be its node vector. For
$w=(w_0,\ldots,w_{2d})\in\R^{2d+1}$ let $A_{\theta,w}\in\mathcal V_K$
be the unique phase function with values $w_i$ at $i\theta$. We estimate its difference from a polynomial in the rescaled time $s$. If $q=\sum_{i=0}^{2e}c_i s^i$ has bounded coefficients, $1\le e\le d$, set $m=2(d-e+1)$. Parity of $V_i$ makes the first possible Taylor error of $V_i(t)-t^i$ of degree $2d+2$ for even $i$ and $2d+1$ for odd $i$. Since the largest odd index in $q$ is $2e-1$, Taylor's estimate near zero and boundedness of the phase functions elsewhere give
\[
 \left|\sum_i c_i\widehat V_i(s)-q(s)\right|\le C\theta^m(1+|s|^{2d+2})\qquad(s\in\R).
\]
At the fixed nodes the discrepancy is $O(\theta^m)$. The uniformly bounded inverse of the scaled evaluation matrix shows that the coefficients of $A_{\theta,w}(\theta s)$ in the $\widehat V_i$ basis differ from the padded coefficients of $q$ by $O(\theta^m+|w-v(q)|)$. Since $|\widehat V_i(s)|\le C(1+|s|^i)$, we obtain the common node estimate
\[
 |A_{\theta,w}(\theta s)-q(s)|\le C(\theta^m+|w-v(q)|)(1+|s|^{2d+2}).
\]
The constants are uniform for bounded polynomial coefficients.

\subsection{Necessary tests on limiting times}

Compact-uniform convergence commutes with any fixed positive iterate because the finitely many images of a compact interval stay in common compact intervals, where the limiting maps are uniformly continuous. Thus a limit solves the endpoint equation and is an increasing homeomorphism by the preceding argument. For fixed \(x<y\), let \(U_j(s)\) be the trigonometric continuation of the normalized orbit difference, with frequencies \(k\theta_j\). Then
\begin{equation}\label{basisconv}
 U_j(s)\longrightarrow Q_{x,y}(s)\quad\text{uniformly for bounded }s .
\end{equation}
Convergence follows by interpolation in the scaled Taylor basis, since the normalized values at the fixed integer nodes converge. 
We first verify~\eqref{phases} for the limiting time set. An irrational subsequence permits every fixed real time; along a rational subsequence with $p\to\infty$, the mesh $1/p$ tends to zero. Otherwise, after removing a finite prefix, every numerator belongs to the finite set $S$. Each convergent sequence of sample times has a subsequence in one fixed closed lattice, and every recurring lattice contributes all its points. In particular $D$ is closed, $D+\Z=D$, and $\Lambda_{\theta_j}\subset D$ for all sufficiently large $j$. The dilation $x\mapsto rx$ is exact at every angle and may be used on a discarded finite prefix, including with prescribed slopes if $a\le r\le b$.

At an irrational ratio, positivity at integer times gives nonnegativity on the full phase circle by density. At a reduced ratio \(p/q\), every \(s=k/p\) has exactly the same phase as any integer \(n\) solving \(p n\equiv k\pmod q\). This also applies to each of the two differences expressing the slope inequalities in~\eqref{bounds}, since shifting the time once advances every orbit by one application of the map. Along an irrational subsequence one may therefore test any fixed \(s\). Along a subsequence with \(p\to\infty\) one may test the nearest point of \(p^{-1}\Z\) to \(s\). For a recurring \(p\) one tests each point of its lattice along that subsequence. Equation~\eqref{basisconv} proves the necessary origin and slope tests for every fixed spectrum.

\section{Reconstruction in dilation coordinates}\label{construct}
To recover an increasing map from its orbit inequalities, we construct a conjugacy to the dilation by prescribing its derivative on successive dilation intervals.
\subsection{Recovering the map from its slopes on dilation intervals}
Let \(f\) be any increasing endpoint homeomorphism for \(P_0(z)=(z-r)^{2d+1}\). The construction uses only the endpoint equation and monotonicity. For the dilation it is immediate. Otherwise work on one ray at a time, using $x\mapsto-f(-x)$ on $x>0$ for
the reflected negative ray. In this construction write $h$ for the
conjugacy on the chosen positive-coordinate ray. The two resulting
maps $h_+$ and $h_-$ give a global coordinate equal to $h_+(t)$
for $t>0$, $-h_-(-t)$ for $t<0$, and zero at zero.
Use $[1,r)$ for the unique cell representation $t=r^n u>0$, and
include $r$ when checking continuity at the joins. To obtain a conjugacy between multiplication by $r$ and the map on the chosen ray, choose \(x_0>0\) and map \([1,r]\) increasingly and homeomorphically to \([x_0,f(x_0)]\) in ray coordinates. Extend by \(h(r^n u)=f^{\circ n}(h(u))\). Since the forward orbit diverges and the backward orbit tends to zero, \(h\) is a homeomorphism of the ray. Write
\[
 r^{-n}h(r^n u)=\sum_{j=0}^{2e} A_j(u)n^j,\qquad 1\le u\le r,
\]
where \(2e\) is the maximal orbit degree on the whole line. \par\smallskip
\noindent\emph{A Lipschitz parametrization.}
The coefficients can be taken Lipschitz, although no such regularity of \(f\) is assumed. Let \(\rho\) be the increasing homeomorphism of \([1,r]\) obtained by affinely rescaling \(u+\sum_{i=0}^{2e}h(r^iu)\) to have endpoints \(1,r\). Extend it by \(\rho(r^nu)=r^n\rho(u)\). For $1\le u<v\le r$ and $0\le i\le2e$, monotonicity gives
\[
 0\le h(r^iv)-h(r^iu)\le C\bigl(\rho(v)-\rho(u)\bigr),
\]
where $C$ is the reciprocal of the positive affine rescaling factor.
Hence after replacing \(h\) by \(h\circ\rho^{-1}\), each node function
\(u\mapsto h(r^iu)\) is Lipschitz. This replacement does not change
\(f=h(r\,\id)h^{-1}\), since \(\rho\) commutes with dilation.
The coefficients \(A_j\) are fixed linear combinations of the node
functions by polynomial interpolation at \(0,\ldots,2e\).

\par\smallskip
\noindent\emph{The polynomial densities.}
At points of simultaneous differentiability of all the $A_j$, define
\[
 q_u(s)=\sum_{j=0}^{2e} A_j'(u)s^j.
\]
The coefficients are uniformly bounded. Differentiating
$r^{-n}h(r^nu)=\sum_j A_j(u)n^j$ in $u$ cancels the factors $r^{-n}$ and $r^n$,
giving $h'(r^nu)=q_u(n)$ for every integer $n$ at such $u$. Almost-everywhere statements and essential suprema use Lebesgue
measure. The cell boundaries and the set where simultaneous differentiability fails are null sets. For $u<w$ in the fundamental interval, the difference of the two orbit polynomials is
the orbit secant at $h(u),h(w)$ on the positive ray, or at the ordered
points $-h(w)<-h(u)$ on the negative ray. In particular, \(q_u(n)\ge0\) for every integer \(n\). If the origin test~\eqref{positivity} holds, difference quotients give \(q_u\ge0\) on \(D\). If also~\eqref{bounds} holds, the two polynomials \(r\E q_u-aq_u\) and \(bq_u-r\E q_u\) are also nonnegative there. The single set of simultaneous differentiability suffices for every $s$, since only finitely many coefficient functions are involved.

More generally, suppose the secants satisfy $Q_{x,y}^{(\nu)}\ge0$ on a prescribed set of times, for some nonnegative integer $\nu$. On each ray the secant divided by $w-u$ has coefficients $(A_i(w)-A_i(u))/(w-u)$. At a point of common differentiability these coefficients converge to $A_i'(u)$ as $w\downarrow u$. Differentiation in the polynomial variable $s$ is a fixed linear operation on the coefficient space, so $q_u^{(\nu)}\ge0$ on that same time set. Since translation $s\mapsto s+1$ is linear on the coefficient space, the same reasoning applies to derivatives of the slope comparison polynomials. In particular, the tests at secondary zeros in Section~\ref{sec:secondary} pass from secants to densities. 

\par\smallskip
\noindent\emph{Integration through zero.}
The map \(h\) is the primitive from zero of these cellwise derivatives. Indeed it is absolutely continuous on each closed cell, and \(\sum_{n<0}r^n(1+|n|^{2e})<\infty\) controls the sum through zero. More explicitly, on the positive-coordinate ray the fundamental theorem of calculus on finitely many cells gives
\[
 h(t)-h(r^{-N})=\int_{r^{-N}}^t h'(v)\,dv\qquad(r^{-N}<t).
\]
Letting $N\to\infty$, the left side tends to $h(t)$ by backward
convergence and the integral converges absolutely by the cell bound.
This recovers the original conjugacy without any Lipschitz hypothesis on $f$.

\subsection{The general integration step}\label{generalintegration}
For a fixed spectrum \(K\), suppose a measurable density on each ray has, for almost every fundamental parameter \(u\), the form \(w_\theta(r^n u)=A_u(n\theta)\) with \(A_u\) a real trigonometric polynomial using only frequencies \(0\) and \(\pm k\), \(k\in K\). Suppose also that $0<c_\theta\le w_\theta\le M_\theta<\infty$ almost everywhere on both rays, with bounds allowed to depend on the angle. Integrate each density from zero in positive ray coordinates. The
two primitives join at zero after reflection on the negative side.
Both the resulting coordinate and its conjugate of the dilation
are bi-Lipschitz, with constants allowed to depend on the angle.
If \(a w_\theta(t)\le r w_\theta(rt)\le b w_\theta(t)\) almost everywhere in these coordinates, integration between arbitrary preimages gives slopes in \([a,b]\), including across zero by addition. 

Let \(H_\theta\) denote the resulting global primitive. Then
\[
 f_\theta=H_\theta\circ(r\,\id)\circ H_\theta^{-1}
\]
satisfies $P_\theta[f_\theta]=0$. To see this, write \(P_\theta(z)=\sum p_l z^l\). On either ray the derivative of \(\sum_l p_l H_\theta(r^l t)\) equals \(\sum_l p_l r^l w_\theta(r^l t)\) in positive coordinates. At $t=r^n u$, write $w_\theta(r^n u)=A_u(n\theta)$ for the phase
function defining the density. The sequence $B_n=r^n A_u(n\theta)$
satisfies the characteristic recurrence. The derivative above is
$r^{-n}\sum_l p_l B_{n+l}=0$ wherever all the summand derivatives exist. For each of the finitely many dilations the exceptional set for the derivative is null, and the union over the countably many fundamental cells is still null. The sum of the primitives is therefore locally absolutely continuous with derivative zero almost everywhere. Since it vanishes at zero, it is zero throughout. Substitution at \(t=H_\theta^{-1}(x)\) yields the equation of iteration.

\paragraph{Equal-modulus roots cannot always be discarded.}
For $K=\{1\}$ and $0<\theta<\pi$, take on both rays the cell densities $w(r^nu)=2+\cos(n\theta)$, $1\le u<r$, and integrate with reflection as above. The resulting map satisfies the cubic equation with polynomial $(z-r)(z^2-2r\cos\theta\,z+r^2)$ and has slope $r(2+\cos((n+1)\theta))/(2+\cos(n\theta))$ on the image of the $n$th cell. At $n=0$ this slope differs from $r$. Thus deleting the conjugate pair changes the solution set, even among increasing globally bi-Lipschitz maps. This gives a negative instance of the unrestricted elimination assertion in Problem~6.1 of \cite{DM}. The limit problem studied here asks instead how much of the enlarged solution class persists as the roots coalesce.

\subsection{Feasibility of prescribed slopes}\label{capsection}
Suppose the slope tests~\eqref{bounds} hold. For each secant, positivity on the integers implies \(Q(n+1)/Q(n)\to1\) as \(n\to+\infty\), so \(a\le r\le b\). If \(a=r\) or \(b=r\), every \(Q\) is monotone on \(\Z\) and positive there. A nonconstant polynomial positive on \(\Z\) has even degree and tends to infinity at both ends, precluding monotonicity. Thus every \(Q\) is constant, which with \(f(0)=0\) gives \(f=r\id\). We may assume \(a<r<b\).

\subsection{Convergence of the reconstructed maps}\label{ratesec}
Suppose the positive density for $H_\theta$ differs from the endpoint
density by at most $C\varepsilon_\theta(1+|n|^L)$ on both rays on the
$n$th cell, where $L$ is fixed and $\varepsilon_\theta\to0$.
On any bounded parameter interval the indices are bounded above.
Since $\sum_{n\le n_0} r^n(1+|n|^L)<\infty$, integration from zero
gives compact-uniform convergence $H_\theta\to h$. Fix a compact
interval $J$ in the input variable of $f$ and choose parameters
$T_-<T_+$ such that $J\subset(h(T_-),h(T_+))$. For small $\theta$,
$J$ also lies in $(H_\theta(T_-),H_\theta(T_+))$. Thus the inverse
images of $J$ stay in $[T_-,T_+]$. For $x\in J$ and
$t=H_\theta^{-1}(x)$, the difference $|h(t)-x|$
tends to zero uniformly. Uniform continuity of $h^{-1}$ on a compact
interval containing $J$ and $h([T_-,T_+])$ gives
$H_\theta^{-1}\to h^{-1}$ uniformly on $J$. Consequently $H_\theta(r\,\id)H_\theta^{-1}$ converges to
$f=h(r\,\id)h^{-1}$ uniformly on compacts.

\subsection{A cell construction for testing the conditions}\label{examples}
A polynomial that is positive at integer times gives an endpoint with prescribed secants on a fundamental cell. Let \(p\) be a polynomial of degree at most \(2d\), positive on the integers. For $t\ne0$ set $I(t)=\lfloor\log_r|t|\rfloor$ and let
$h(t)=\int_0^t p(I(v))\,dv$, with the integrand defined arbitrarily at zero.
Thus $h$ is odd and has slope $p(i)$ on the positive cell $[r^i,r^{i+1}]$.
The polynomial growth of $p(i)$ makes the cell increments summable at zero;
positivity and $\inf_{i\in\Z}p(i)>0$ give divergence at infinity. The last
inequality follows because $p$ is a positive constant or has even degree
and positive leading coefficient. Thus $h$ is an increasing homeomorphism.
For \(f=h(r\,\id)h^{-1}\) and \(u<v\), its normalized orbit difference is
\begin{equation}\label{exampleintegral}
 Q_{h(u),h(v)}(s)=\int_u^v p\big(s+\lfloor\log_r|t|\rfloor\big)\,dt .
\end{equation}
Indeed, for $n\in\Z$ the normalized difference is
$r^{-n}(h(r^n v)-h(r^n u))$. Substitute $w=r^nt$ in the integral defining
this difference and use $I(r^nt)=n+I(t)$ for $t\ne0$. The resulting
integral in~\eqref{exampleintegral} is a polynomial in $s$ of degree at most
$\deg p$, since each coefficient is integrable through zero by geometric
decay. Taking one endpoint zero gives the repeated-root recurrence; hence
$f$ solves $P_0[f]=0$. On a subinterval $1<u<v<r$ the secant is exactly
$(v-u)p(s)$, so the maximal orbit degree is $\deg p$.

Moreover, on $[h(r^i),h(r^{i+1})]$ the map $f$ is affine of slope
$r p(i+1)/p(i)$. The same slopes occur on the reflected cells. Their
infimum is positive and their supremum finite, because the ratios are
positive and tend to one as $i\to\pm\infty$. Summing the cell inequalities
and using continuity at zero gives global bi-Lipschitz bounds for $f$;
no global upper bound for the slopes of $h$ is needed.

For an integer-translation-invariant time set containing $\Z$,
nonnegativity of all secants is equivalent to nonnegativity of $p$ on that
set: use the positive integral for sufficiency and one fundamental-cell
secant for necessity. The same observation applies to its slope comparisons
and, by coefficientwise integration, to its derivatives on the
integer-translation-invariant sets of Section~\ref{sec:secondary}.

\section{The sampled cones and the degree bound}\label{general}
We first characterize attainable endpoints using finite-dimensional cones of node values and then determine their possible orbit degrees.
We work with a fixed spectrum $K=\{k_1,\ldots,k_d\}$, with the notation of Section~\ref{nec}. If an original spectrum $K_0$ has common divisor $g=\gcd K_0$, put $K=K_0/g$.
The characteristic polynomials satisfy $P_{\theta,K_0}=P_{g\theta,K}$
identically. Thus both the exact equations and the endpoint equation
are unchanged, but the limiting time sets must be formed with the
new angles $g\theta$. This justifies the assumption $\gcd K=1$.

\subsection{A finite-dimensional test for individual endpoints}
Let $A_{\theta,v}$ be the phase interpolant of Section~\ref{nec}.

Let \(C_\theta\subset\R^{2d+1}\) be the closed convex cone defined by \(A_{\theta,v}(t)\ge0\) on the closure of the integer samples \(\{n\theta\bmod 2\pi:n\in\Z\}\). In coefficient coordinates the full-circle test asks that an affine functional be nonnegative on the trigonometric moment curve. The convex hull of that curve is the object studied in \cite[\S 5]{SSS}. At a rational angle ratio with denominator \(q\), the nonnegativity test consists of \(q\) linear inequalities in the node vector (two more per phase when slopes are prescribed). At an irrational ratio the nonnegativity test applies to the interpolating trigonometric polynomial on the whole circle. As in Section~\ref{capsection}, an endpoint with prescribed slopes must have \(a\le r\le b\); otherwise no such recovery is possible. For \(0<a\le r\le b<\infty\), add the two inequalities
\[
 aA_{\theta,v}(t)\le r A_{\theta,v}(t+\theta)\le bA_{\theta,v}(t)
\]
on the same set, and use this smaller cone throughout.

For a nonempty closed convex cone $C$, the distance function $\dist(\cdot,C)$
is positively homogeneous, subadditive and 1-Lipschitz, by scaling,
addition and the triangle inequality. The Euclidean nearest-point
projection $\Pi_C$ exists and is unique by closedness and strict convexity
of squared distance. Its variational inequality
$(v-\Pi_Cv)\cdot(w-\Pi_Cv)\le0$ for $w\in C$ implies nonexpansiveness,
by applying it to two projected points.

\begin{theorem}\label{conetest}
Let \(f\) be an increasing endpoint homeomorphism with \(P_0[f]=0\) for \(P_0(z)=(z-r)^{2d+1}\). Along any prescribed sequence it admits compact-uniform exact approximation if and only if, for every \(x<y\),
\begin{equation}\label{conedist}
 \dist\big((Q_{x,y}(i))_{i=0}^{2d},C_{\theta_j}\big)\longrightarrow0 .
\end{equation}
All approximants may be taken individually globally bi-Lipschitz. With the additional two cone inequalities the criterion is equivalent to approximation with slopes in \([a,b]\).
\end{theorem}
\begin{proof}
\emph{Necessity.} Fix $x<y$. The node vector of the normalized orbit difference of an exact approximant belongs to $C_{\theta_j}$: order gives the sampled inequalities, and continuity extends them to the sample closure, including the prescribed slope comparisons. Compact-uniform convergence gives convergence of the finitely many iterates and hence of their node vectors to $v(Q_{x,y})$. Its distance to the cone must therefore tend to zero. The homeomorphism and orbit arguments in Section~\ref{nec} require only distinct frequencies and \(\max K\cdot\theta<\pi\), which hold eventually.

\emph{A common limit cone.} Write \(C=\{v:\dist(v,C_{\theta_j})\to0\}\). It is a closed convex cone because homogeneity and subadditivity of distance to each cone give the cone operations, and all the distance functions are 1-Lipschitz. On every compact subset of \(C\) the distances tend to zero uniformly: cover it by a finite \(\varepsilon\)-net in \(C\), use pointwise convergence at its centers, and then the common Lipschitz constant. In particular the convergence is uniform on the closure of each bounded subset of \(C\), since this closure is compact and contained in $C$.

\emph{From secants to densities.} On each ray use the parametrization of Section~\ref{construct}, which depends only on the endpoint equation and monotonicity. In positive ray coordinates, for $u<w$ in the fundamental interval the vector
\[
 \left(\frac{r^{-i}(h(r^i w)-h(r^i u))}{w-u}\right)_{i=0}^{2d}
       =\frac{v(Q_{h(u),h(w)})}{w-u}
\]
belongs to $C$ by the hypothesis and positive homogeneity. On the reflected ray the secants are those of the reflected map, equivalently of the original map with the endpoints reversed and negated. Letting $w\downarrow u$ at the common differentiability points gives $v(q_u)\in C$ by closedness. These vectors are bounded by the common coefficient bound of the density polynomials. The preceding compactness argument thus gives uniform convergence of their distances to $C_{\theta_j}$.

At degree zero the dilation is exact with every feasible slope interval.
\par\smallskip
\noindent\emph{Projection and integration.}
Take a nondilation endpoint of maximal orbit degree $2e$, and put
$m=2(d-e+1)$. We have just proved that
\[
 \delta_{\theta_j}:=\max_{\text{two rays}}\operatorname*{ess\,sup}_{1<u<r}
        \dist(v(q_u),C_{\theta_j})\longrightarrow0.
\]
For each angle let $w_u=\Pi_{C_\theta}v(q_u)$. This depends measurably on $u$, since the projection is continuous. The node estimate of
Section~\ref{nec} gives, uniformly for almost every $u$,
\[
 |A_{\theta,w_u}(\theta n)-q_u(n)|
 \le C(\delta_\theta+\theta^m)(1+|n|^{2d+2}).
\]
Define the recovered density on the cell by
\[
 w_\theta(r^nu)=A_{\theta,w_u}(n\theta)+\theta^m.
\]
The added constant makes every sampled value strictly positive,
without destroying the slope comparisons when $a\le r\le b$.
The projected node vectors are bounded, since $0\in C_\theta$ and
projection is nonexpansive. For each fixed angle the phase coefficients
are therefore bounded uniformly in $u$. The density has a positive
lower bound and a finite upper bound at that angle. Sections
\ref{generalintegration} and~\ref{ratesec} give a single family of
individually bi-Lipschitz exact maps converging uniformly on compacts,
with the prescribed slopes when imposed.

\end{proof}

Only the sufficiently late angles are needed in this test; a finite
prefix may use the dilation. If a prescribed interval excludes $r$,
there is no endpoint with that recovery. If $a=r$ or $b=r$, only the
dilation is possible by Section~\ref{capsection}.

\paragraph{Comparison of endpoint classes.}
For a path $\Theta=(\theta_i)$, let $\mathcal P_\Theta$ be the cone of real polynomials $q$ of degree at most $2d$ for which $\dist(v(q),C_{\theta_i})\to0$, using the node interpolation in Section~\ref{nec}. Either omit slopes throughout or fix the same interval $0<a\le r\le b$ for the cones and the endpoint classes being compared. The cone $\mathcal P_\Theta$ is closed, convex, contains the constant $1$, and is invariant under every integer translation. For the last assertion, choose interpolants in the sampled cone whose node vectors converge to $v(q)$. Translating by any fixed integer multiple of $\theta_i$ preserves the sampled cone, including its slope comparisons. The scaled interpolation basis of Section~\ref{nec} gives convergence of the translated node vectors to $v(q(\cdot+n))$ for every fixed $n\in\Z$. In particular every member of $\mathcal P_\Theta$ is nonnegative on $\Z$.

Write $\mathcal F_\Theta$ for the corresponding endpoint class. For two paths with the same spectrum and slope convention,
\[
 \mathcal F_{\Theta_1}\subseteq\mathcal F_{\Theta_2}
 \quad\Longleftrightarrow\quad
 \mathcal P_{\Theta_1}\subseteq\mathcal P_{\Theta_2}.
\]
The reverse implication follows from Theorem~\ref{conetest}. For the forward implication, argue by contraposition: take $q\in\mathcal P_{\Theta_1}\setminus\mathcal P_{\Theta_2}$. Since the latter cone is closed, $p=q+\varepsilon$ remains outside it for sufficiently small $\varepsilon>0$, and belongs to the former cone. It is strictly positive on the integers. Form the endpoint of~\eqref{exampleintegral} with cell polynomial $p$. Every secant is a coefficientwise convergent positive sum of integer translates of $p$ (the negative-cell tail is summable by geometric decay), so lies in $\mathcal P_{\Theta_1}$. A secant inside the fundamental cell is a positive multiple of $p$, and therefore fails the criterion for $\Theta_2$. This proves the equivalence. Thus equality of endpoint classes is equivalent to equality of their limiting polynomial cones; the arithmetic data describing a cone need not be unique.

\subsection{A path-independent degree test}
For a nonzero \(H\in\mathcal V_K\) that is nonnegative on the whole circle and vanishes at zero, its order of vanishing at zero is even and at most \(2d\) by the derivative Vandermonde above. Let \(2h(K)\) be the largest such order. The function \(1-\cos(k_1t)\) shows that \(h(K)\ge1\).

\begin{theorem}\label{contact}
On every prescribed path the possible maximal orbit degrees of limit maps are exactly
\[
                       0,2,\ldots,2h(K).
\]
For each allowed degree one may choose an endpoint that works for all paths. Moreover, for every fixed strict interval $0<a<r<b<\infty$, the same list of degrees occurs with that common slope interval on all paths. If $a=r$ or $b=r$ (and $a\le r\le b$), the list reduces to degree zero; if the interval excludes $r$, the class is empty.
\end{theorem}
\begin{proof}
\emph{Necessity.}
Choose an orbit of maximal positive degree \(j=2e\) for a limit of exact maps. If the initial point is negative, reflect the limit and all sufficiently late approximants by conjugation with $x\mapsto-x$; this preserves the equations and all slope bounds. The initial point is now positive, so the normalized values of the approximants are \(B_\theta(n\theta)>0\) and converge on fixed integer nodes to a polynomial \(q(n)\) of degree \(j\) with positive leading coefficient. The \(j\)th forward difference at zero tends to the nonzero constant \(j!\,[s^j]q\). On the phase side its magnitude is bounded by \(\theta^j\|B_\theta^{(j)}\|_\infty\), by integrating the derivative over \([0,\theta]^j\). Since the frequency space is fixed, this implies \(M_\theta=\|B_\theta\|_\infty\ge c\theta^{-j}\). Along a subsequence \(B_\theta/M_\theta\) tends with all derivatives to some \(H\) of norm one. It is nonnegative on the whole circle. At an irrational angle the
samples are dense. At a reduced rational ratio $p/q_0$, the phase mesh
has spacing $2\pi/q_0$, which tends to zero as the angle tends to zero.

At nodes \(i\theta\), \(0\le i<j\), the normalized functions \(G_\theta=B_\theta/M_\theta\) are \(O(\theta^j)\). Their $j$th derivatives are uniformly bounded by finite-dimensionality, so Taylor's formula yields
\[
 \sum_{l=0}^{j-1}\frac{i^l}{l!}\theta^l G_\theta^{(l)}(0)
       =O(\theta^j)\qquad(0\le i<j).
\]
The fixed matrix $(i^l/l!)_{0\le i,l<j}$ is invertible. Hence
$G_\theta^{(l)}(0)=O(\theta^{j-l})$ for every $l<j$. Thus \(H\)
vanishes to order at least \(j\), proving necessity. The subsequence is used only in this necessity argument.

\emph{Existence at each allowed degree.}
Start with a nonnegative profile of order \(2h(K)\). Symmetrization preserves its positive leading Taylor coefficient, so it can be taken even. For any such profile of order \(2l>2\), the function \(H+\delta H''\) stays nonnegative on the circle for sufficiently small \(\delta>0\). Near every zero this follows because the zero has finite even order with positive leading coefficient, so \(H''\ge0\) there. Away from these finitely many neighborhoods \(H\) has a positive minimum. The new profile is in the same frequency space and has order exactly \(2l-2\) at zero. Repetition gives, for every desired \(j=2e>0\), an even profile scaled to \(H(t)=t^j+O(t^{j+2})\).

Let the endpoint be defined by~\eqref{exampleintegral} with cell densities \(1+n^j\). A secant within a fundamental cell has degree exactly \(j\). For the approximating conjugacy take the densities \(1+\theta^{-j}H(n\theta)\). These are at least one, periodic as functions of the phase, and use only frequencies in \(\{0\}\cup(\pm K)\). At every fixed index $n$ the densities tend to $1+n^j$.
The Taylor expansion at zero and periodic boundedness away from zero
give $|H(t)|\le C|t|^j$ for all real $t$. Thus the bound
$C(1+|n|^j)$ holds for every integer $n$ uniformly in the small angle,
in particular for the negative indices used in integration from zero.
On a bounded parameter interval, integrate first over finitely many
cells, using convergence at each fixed index. The sum of
$r^n(1+|n|^j)$ controls the remaining tail near zero uniformly.
The primitive coordinates thus converge uniformly on compacts, and
the inverse-convergence argument of Section~\ref{ratesec} gives exact
maps converging on compacts along the full path. Degree zero is realized by the dilation.

\emph{Prescribed common slopes.}
For prescribed slopes with $a<r<b$, choose $0<\lambda<1$ so that $r\lambda\ge a$ and $r/\lambda\le b$, and use the probability weights
\[
 c_l=\frac{1-\lambda}{1+\lambda}\lambda^{|l|}\qquad(l\in\Z).
\]
Write $p_0(n)=1+n^j$ and $p_\theta(n)=1+\theta^{-j}H(n\theta)$
for the cell densities. For both $\theta=0$ and $\theta>0$, replace
these densities by their positive averages
$q_\theta(n)=\sum_{l\in\Z}c_l p_\theta(n+l)$. The exponential weights and the uniform polynomial bound give absolute convergence and $|q_\theta(n)|\le C'(1+|n|^j)$. The limit $q_0$ is a polynomial of degree exactly $j$ with leading coefficient one. At each nonzero angle the average is in the same trigonometric frequency space, since each coefficient is averaged by an absolutely convergent series; $q_\theta\ge1$. Since $\lambda c_l\le c_{l-1}\le c_l/\lambda$, reindexing the positive sum gives
\[
 a q_\theta(n)\le r q_\theta(n+1)\le b q_\theta(n).
\]
Dominated convergence at fixed $n$ gives $q_\theta(n)\to q_0(n)$.
The same cell and tail argument constructs one endpoint of degree $j$
and exact approximants on all paths with the required slopes. Necessity of the boundary alternatives follows from Section~\ref{capsection}, including the endpoint slope inequalities on integer secants. In the case $a\le r\le b$ the dilation satisfies the required bounds.
\end{proof}

There is a finite algebraic test for \(h(K)\). Write \(T_k(\cos t)=\cos(kt)\) for the Chebyshev polynomial. By even symmetrization and normalization of the positive circle mean, \(h(K)\ge e\) if and only if there are real \(b_k\) such that
\begin{equation}\label{cheb}
 F(X)=1+\sum_{k\in K} b_k T_k(X)\ge0\quad(-1\le X\le1),
 \qquad (1-X)^e\mid F(X).
\end{equation}
The factor $1-X$ becomes a zero of order two at $t=0$ under $X=\cos t$. The coefficients of the test are rational, so it is a finite real algebraic feasibility problem. Section~\ref{sec:eleven-roots} illustrates this criterion for the spectrum
$K=\{1,12,13,14,15\}$.

\section{A fixed cone for real limiting times}\label{quantitative}
Let $C_\theta^*$ denote the full-circle node cone, including the slope comparisons when prescribed. It agrees with $C_\theta$ for an irrational angle ratio. At rational angles the spacing of the phase grid is $2\pi/q=\theta/p$. The following estimate controls the discrepancy between the two cones as $p$ increases.

\begin{lemma}\label{mesh}
For fixed $K$ and sufficiently small reduced rational angles
$\theta=2\pi p/q$, there is an even nonnegative trigonometric
polynomial $J$ of circle mean one with the following properties.
For the phase interpolant $A$ of $v\in C_\theta$, the node vector of
$J*A$ belongs to $C_\theta^*$. If $p\to\infty$ while $v$ stays
bounded, this new node vector differs from $v$ by $o(1)$. Finally,
if $X=t/\theta$ with $t\in[-\pi,\pi]$ distributed with density $J$
relative to normalized Haar measure, then
$\mathbb E|X|^l\le C_{K,l}p^{-l}$ for $1\le l\le 2d+1$.
\end{lemma}
\begin{proof}
Write \(M=\max K\), choose an integer \(B>d+2\), and put \(N=\lfloor q/(2B)\rfloor\). Let \(J\) be the nonnegative trigonometric polynomial proportional to
\((\sin(Nt/2)/\sin(t/2))^{2B}\), normalized to have circle mean one. Its Fourier degree is \(B(N-1)<q-M\) for large \(q\), since
$B(N-1)\le q/2-B$ and $M$ is fixed. The elementary Jackson kernel estimate
\[
 J(t)\le C_B N(1+N|t|)^{-2B},\qquad |t|\le\pi ,
\]
follows by bounding the unnormalized kernel by \(C\min(N,|t|^{-1})^{2B}\) and integrating on \(|t|\le1/N\) for the lower bound on its mean. See also \cite[Section~1.2.4, (1.2.16)--(1.2.19)]{Temlyakov}.

Set \(A=A_{\theta,v}\) and \(t_l=2\pi l/q\). Form the positive average
\[
 \widetilde A(t)=q^{-1}\sum_{l=0}^{q-1}J(t-t_l)A(t_l).
\]
Discrete Fourier orthogonality identifies this average with $J*A$ (convolution for normalized Haar measure). Indeed a mode $h$ of $J$ and a mode $k$ of $A$ interact only if $h\equiv k\pmod q$, and the degree bound gives $|h-k|<q$. Thus $\widetilde A\in\mathcal V_K$ and is nonnegative on the circle. Translation by $\theta$ permutes the grid, so the same average also preserves both slope comparisons.

The bound on $J$ gives a moment of order $l$ at most $Cq^{-l}$
in the phase variable for $1\le l\le 2d+1$. Rescaling by $\theta$
gives the stated moment estimate since $q\theta=2\pi p$.

The scaled interpolant $F(s)=A(\theta s)$ satisfies
$|F(s)|\le C|v|(1+|s|^{2d})$ and has uniformly bounded first
derivative on bounded intervals when $v$ stays bounded.
These bounds follow from the scaled Taylor basis and its node inverse.
At each fixed node $n$ the change is $\mathbb E(F(n-X)-F(n))$.
For $|X|\le1$ the first derivative bounds the integrand by $C|X|$.
For $|X|>1$ the growth estimate bounds it by $C|X|^{2d}$.
The moment estimates make both contributions tend to zero as
$p\to\infty$. This proves the node convergence.
\end{proof}

Set $x=\tan(\theta/2)$ and choose a rational $x_0>0$ small enough for node interpolation. With all slope parameters fixed, define
\[
 L_K=\{v:(0,v)\in\overline{\{(x,w):0<x<x_0,\ w\in C^*_{2\arctan x}\}}\}.
\]
The dependence on $r,a,b$ is suppressed when slopes are prescribed.

\begin{theorem}\label{densephase}
Let $f$ be an increasing homeomorphism satisfying $P_0[f]=0$.
If it is attainable on a path with $D=\R$, then
$v(Q_{x,y})\in L_K$ for every $x<y$. Conversely, if all these vectors
belong to $L_K$, then $f$ is attainable on every prescribed path,
with individually bi-Lipschitz approximants. Both implications use
the cone with slope comparisons when approximation with prescribed
slopes is required. The cone $L_K$ has a finite semialgebraic
description obtainable by real quantifier elimination, with $r,a,b$
as real parameters in the slope-constrained case.
\end{theorem}
\begin{proof}
Write $A(t)=\sum_{k=-M}^M a_k e^{ikt}$, where $M=\max K$, $a_{-k}=\overline{a_k}$ and missing frequencies have zero coefficients. By Fej\'er--Riesz factorization \cite[proof of Theorem~5.2]{SSS}, $A\ge0$ on the circle exactly when there is a Hermitian matrix $G\succeq0$ such that
\[
 a_k=\sum_{i=0}^{M-k}G_{i,i+k}\qquad(0\le k\le M).
\]
Indeed these are the coefficients of $Z(t)^*GZ(t)$ with $Z(t)=(1,e^{it},\ldots,e^{iMt})^{\mathsf T}$. The node equations are linear at fixed $\theta$, and a separate Gram matrix represents each slope comparison. This gives a semidefinite feasibility test for $C_\theta^*$ at each positive angle.

For the limit, put $C(x)=C^*_{2\arctan x}$. Since $e^{i\theta}=(1+ix)/(1-ix)$, the Gram conditions and node equations are semialgebraic jointly in $x,w$, using real and imaginary parts. Real quantifier elimination \cite[Theorems~2.76--2.77]{BPR} applies to the closure defining $L_K$, with $r,a,b$ fixed before taking the closure. It also gives semialgebraicity of $d_v(x)=\dist(v,C(x))$, since the minimum is attained in the closed cone. It is bounded by $|v|$ and has a limit as $x\downarrow0$. If its lower and upper limits differed, a level strictly between them would give two disjoint semialgebraic subsets of the positive axis both accumulating at zero, contrary to the interval decomposition in one variable. Consequently
\[
 v\in L_K\quad\Longleftrightarrow\quad \lim_{x\downarrow0}d_v(x)=0.
\]
Homogeneity, subadditivity and the common Lipschitz constant one of the distance functions imply that $L_K$ is a closed convex cone.

\emph{Necessity when $D=\R$.} If a path with \(D=\R\) admits exact approximation, fix a secant vector. By Theorem~\ref{conetest} its distances to the sampled cones tend to zero. If there are infinitely many irrational ratios, sampled and
full-circle cones coincide on that subsequence. Otherwise take a
rational subsequence with $p\to\infty$. Its nearest sampled vectors
are bounded, and Lemma~\ref{mesh} puts them within a distance tending
to zero of the full-circle cones. In either case $d_v\to0$ on a
subsequence, so $v\in L_K$.
\emph{Sufficiency.} If all secant vectors lie in $L_K$, their distances
to the full-circle cones tend to zero by the closure-fiber characterization.
Since $C^*_\theta\subseteq C_\theta$ at every angle, their distances to the
sampled cones also tend to zero, on any path. Theorem~\ref{conetest}
then gives the claimed recovery, with the prescribed slopes when imposed.
\end{proof}
\section{When the test at zero suffices}\label{sec:origin-sufficiency}
We now characterize when the origin test through a given orbit degree suffices for arbitrary paths. A strict profile allows the polynomial cell densities to be replaced by positive trigonometric densities. In Section~\ref{sect:dual} we show that failure of strict positivity gives an additional obstruction.

\subsection{Recovery from a strict profile}\label{sec:strict-recovery}
\begin{strictrecovery}
Let $j$ be a positive even integer with $j\le2d$. Suppose that
$\mathcal V_K$ contains a strict profile of order $j$. On any prescribed
angle sequence, every endpoint of maximal orbit degree at most $j$
which satisfies~\eqref{positivity} is attainable. If it also satisfies
\eqref{bounds}, recovery can preserve the prescribed slope interval.
\end{strictrecovery}
\begin{proof}
The dilation case is immediate. For a nondilation endpoint the feasible
slope interval, if imposed, satisfies $a<r<b$ by Section~\ref{capsection}.
By symmetrization and scaling choose the strict profile even, with
$H(t)=t^j+O(t^{j+2})$. Put
\[
 B_0(t)=1,\qquad B_k(t)=\frac{k!}{j!}H^{(j-k)}(t)\quad(1\le k\le j).
\]
These functions belong to $\mathcal V_K$ and satisfy
$B_k(t)=t^k+O(t^{k+2})$ near zero, with $B_j=H$.

Fix a secant polynomial $Q$. Since it is positive on the integers,
$[s^j]Q\ge0$. Set $S(s)=(B^2+s^2)^{j/2}$, where $B\ge1$.
If slopes are prescribed, choose $B$ large enough that
$r\exp(-j/(2B))>a$ and $r\exp(j/(2B))<b$.
Indeed $|S'/S|\le j/(2B)$, so $S$ and both comparison polynomials
$r\E S-aS$ and $bS-r\E S$ are strictly positive on $\R$.
For fixed $\varepsilon>0$, put $q=Q+\varepsilon S$ and
$c_k=[s^k]q$. Then $c_j>0$, and $q$ and all imposed comparisons
are strictly positive on $D$ by~\eqref{positivity} and~\eqref{bounds}.
Consider the phase functions
\[
 A_i(t)=\sum_{k=0}^j c_k\theta_i^{-k}B_k(t).
\]
Their node vectors converge to $v(q)$ because
$A_i(\theta_i s)\to q(s)$ locally uniformly in $s$.

We claim that $A_i$, and the two phase comparisons when required,
are positive at all sampled phases for sufficiently large $i$.
Otherwise there is a sequence of failures at sampled phases $t_i$;
pass to a subsequence on which the same test fails and the phases
converge on the circle. Away from zero, the uniform limit
$\theta_i^j A_i\to c_j H$ gives positivity. For the comparisons the
limits are $(r-a)c_j H$ and $(b-r)c_j H$, since $\theta_i\to0$.
If the phases converge to zero, take representatives $t_i\to0$
and put $s_i=t_i/\theta_i\in\Lambda_{\theta_i}$.
When $s_i$ is bounded, pass to a further subsequence with $s_i\to s\in D$.
Local uniform convergence at $s_i$ and $s_i+1$ gives the strict
positivity of the corresponding test for $q$ at $s$.
In the remaining case $|s_i|\to\infty$. The Taylor estimates give
\[
 A_i(t_i)\sim c_j s_i^j,\qquad
 A_i(t_i+\theta_i)\sim c_j s_i^j,
\]
since all lower-degree terms are negligible and $(s_i+1)/s_i\to1$.
The comparison functions have the same positive asymptotic multiplied
by $r-a$ or $b-r$. This rules out every failure.

Thus the node vectors of $A_i$ eventually belong to $C_{\theta_i}$.
It follows that
\[
 \limsup_{i\to\infty}\dist(v(Q),C_{\theta_i})\le\varepsilon |v(S)|.
\]
Letting $\varepsilon\downarrow0$ proves the cone condition for the fixed
secant. Theorem~\ref{conetest} turns these individual conditions into
one approximating family, with the prescribed slopes when imposed.
There is no need to make the preceding perturbations uniform over
all secants.
\end{proof}

\begin{corollary}\label{strictprofile}
Suppose a profile of maximal order \(j=2h(K)\) is strictly positive on the punctured circle. On any prescribed angle sequence, with $D$ its limiting time set,
the limits are precisely the increasing homeomorphisms satisfying
$P_0[f]=0$ with maximal orbit degree at most $j$ and
condition~\eqref{positivity}. For a prescribed interval \(0<a\le b<\infty\) of slopes, the only further condition is~\eqref{bounds}.
\end{corollary}
\begin{proof}
Necessity follows from the sample tests of Section~\ref{nec} and the
degree bound of Theorem~\ref{contact}. Sufficiency, including the slope
comparisons, is the recovery lemma above with $j=2h(K)$.
\end{proof}

\subsection{The obstruction from secondary zeros}\label{sect:dual}

We prove the converse of the recovery lemma in Section~\ref{sec:strict-recovery}. If no profile of order $2e$ is strict, separation at the secondary zeros yields a positive combination of point evaluations that acts on $\mathcal V_K$ as a differential operator. This produces an additional necessary condition on limiting secants.

\begin{theorem}\label{dualcriterion}
Fix $1\le e\le h(K)$. The following conditions are equivalent.
\begin{enumerate}
\item There is a nonnegative profile in $\mathcal V_K$ of order exactly
$2e$ at zero which is strictly positive on the punctured circle.
\item On every angle sequence, every increasing solution of $P_0[f]=0$
of maximal orbit degree at most $2e$ satisfying~\eqref{positivity} is
attainable.
\item There exists an angle sequence along which every increasing solution
of $P_0[f]=0$ of maximal orbit degree at most $2e$ satisfying~\eqref{positivity}
is attainable.
\end{enumerate}
Under the first condition the recovery also preserves every feasible
interval of slopes as in~\eqref{bounds}.
If the first condition fails, there is a globally bi-Lipschitz endpoint
of degree $2e$ satisfying both tests on $\R$ for some finite slope interval,
which is unattainable on every angle sequence.
\end{theorem}

\begin{proof}
\emph{(1) implies (2).} The recovery lemma in
Section~\ref{sec:strict-recovery}, applied with $j=2e$, gives the second
condition and the slope assertion. Clearly (2) implies (3).

We prove that (3) implies (1) by contraposition.

\emph{A positive relation at secondary zeros.} At $e=1$ the first condition always holds, since $\sum_{k\in K}(1-\cos kt)$ has order two and is strictly positive off zero by primitivity. We may thus assume $e\ge2$ in the failure case. Take an even nonnegative $H_0$ of order exactly $2e$, as constructed in
Theorem~\ref{contact}. Suppose the first condition fails.
Let $z_1,\ldots,z_m$ represent its nonzero zeros modulo reflection and
$2\pi$. This is a finite nonempty set. Let $W$ consist of the even members
of $\mathcal V_K$ whose derivatives of orders $0,2,\ldots,2e-2$ vanish
at zero. No $B\in W$ can have $B(z_i)>0$ for all $i$. Indeed, for small
$\varepsilon>0$ the function $H_0+\varepsilon B$ would then be positive
on fixed neighborhoods of these zeros. At the origin $H_0(t)/t^{2e}$
has a positive limit and $B(t)/t^{2e}$ is bounded. On the remaining
compact set $H_0$ has a positive minimum. Together these estimates give
a strict profile of order $2e$.

Separating the subspace $\{(B(z_i))_{i=1}^m:B\in W\}$ from the open
positive orthant gives weights $w_i\ge0$, with $\sum_iw_i=1$, whose
weighted sum annihilates this subspace. Indeed, a separating nonzero linear functional vanishes on the subspace, since it is closed under arbitrary real multiples, and is nonnegative on the positive orthant. Testing vectors approaching the coordinate axes shows that the coefficients are nonnegative. Normalize by their sum.

Let $\mu$ assign mass $w_i/2$ to
each of $z_i$ and $-z_i$, adding the two masses if the points coincide.
On even functions in $\mathcal V_K$, integration against $\mu$ annihilates $W$, the kernel of the linear map $B\mapsto(B(0),B''(0),\ldots,B^{(2e-2)}(0))$. It is therefore a linear functional on the image of that map, which extends linearly to $\R^e$. On odd functions both integration against the even measure and all these derivatives vanish. Decomposition into even and odd parts therefore gives
$\int A(u)\,d\mu(u)=\sum_{l=0}^{e-1}b_l A^{(2l)}(0)$ for every
$A\in\mathcal V_K$. Since translation preserves $\mathcal V_K$, applying it to $u\mapsto A(t+u)$ gives real coefficients $b_0,\ldots,b_{e-1}$ independent of $t$ such that
\begin{equation}\label{dualoperator}
 \int A(t+u)\,d\mu(u)=
 \sum_{l=0}^{e-1} b_l A^{(2l)}(t)
 \qquad(A\in\mathcal V_K,\ t\in\R).
\end{equation}
Testing the constant function gives $b_0=1$. If all the other
coefficients vanished, testing $1-\cos kt$ at $t=0$ would place the
support of $\mu$ in the common period set of $K$. Primitivity reduces
that set to zero modulo $2\pi$, whereas $\mu$ is supported away from
zero. Consequently the largest index $j$ with $b_j\ne0$ satisfies $1\le j<e$.

We claim that $b_j>0$. Write $H_0(t)=a_0t^{2e}+O(t^{2e+2})$ with $a_0>0$. In~\eqref{dualoperator}, the term $b_j H_0^{(2j)}$ has lowest order $2e-2j$ among the nonzero terms on the right, and its leading coefficient is $b_ja_0(2e)!/(2e-2j)!$. The left side is nonnegative, and $2e-2j$ is even, so this nonzero coefficient must be positive.

\emph{A necessary inequality for limiting secants.} Suppose $A_i$ are the trigonometric secants of exact approximants,
and write $F_i(s)=A_i(\theta_i s)$. If the values of $A_i$ at
$0,\theta_i,\ldots,2d\theta_i$ converge to the values of a polynomial
$q$ of degree at most $2d$, then $F_i\to q$ with all fixed derivatives
on compact sets. Indeed the scaled interpolation basis of
Section~\ref{nec} converges to the monomials with their derivatives
by Taylor expansion, and its coefficients converge by inversion at the
fixed nodes. For irrational ratios, $A_i$ is nonnegative everywhere; multiplying \eqref{dualoperator} by $\theta_i^{2j}$ and taking the limit at $t=\theta_i s$ gives $q^{(2j)}(s)\ge0$. For rational ratios, positivity is known only on the sample grid, and the
integral in~\eqref{dualoperator} may involve phases off that grid.

Lemma~\ref{mesh} makes the interpolant nonnegative on the entire circle.
When the reduced numerator remains bounded, this smoothing need not
preserve the limiting polynomial. We therefore retain the convolution
in the rescaled time variable and use the moment estimates of that lemma.
For rational ratios take the kernel in Lemma~\ref{mesh}, and let $X_i$
have the law of $t/\theta_i$ when $t\in[-\pi,\pi]$ has that kernel as
its probability density relative to normalized Haar measure. For an
irrational ratio put $X_i=0$. In both cases
$\widetilde A_i(\theta_i s)=\mathbb E F_i(s-X_i)$ is nonnegative on
the circle by the reconstruction in Lemma~\ref{mesh} or by density,
respectively. The kernel bound there gives
$\sup_i\mathbb E|X_i|^{2d+1}\le C_K$ after discarding finitely many
angles, since $q_i\theta_i\ge2\pi$ for a rational denominator $q_i$.

For $0\le l\le j$ the scaled basis and its derivatives give
$|F_i^{(2l)}(s)|\le C(1+|s|^{2d})$ on $\R$. Indeed the coefficients
are bounded and
$|V_k^{(2l)}(t)|\le C|t|^{k-2l}$ when $k\ge2l$, while the terms
with $k<2l$ have bounded scaled derivatives. Local derivative convergence
and the uniform moment bound now give
\[
 \mathbb E F_i^{(2l)}(-X_i)-\mathbb E q^{(2l)}(-X_i)\longrightarrow0.
\]
To obtain this estimate, truncate at $|X_i|\le T$ and bound both tails
by $O(T^{-1})$. Apply~\eqref{dualoperator} to $\widetilde A_i$ at zero and multiply by $\theta_i^{2j}$. Since $\mu$ is positive and $\widetilde A_i\ge0$ on the circle, we obtain
\[
 0\le \sum_{l=0}^j b_l\theta_i^{2(j-l)}
                 \mathbb E F_i^{(2l)}(-X_i).
\]
Here differentiation under the integral is valid because the phase
functions have finite Fourier support. In particular
$\widetilde A_i^{(2l)}(0)=\theta_i^{-2l}\mathbb E F_i^{(2l)}(-X_i)$,
by the chain rule.
The moment estimate bounds each expectation uniformly. All terms with
$l<j$ tend to zero, whereas the last coefficient is $b_j>0$. Replacing the remaining derivative by that of $q$ using the preceding convergence yields
\begin{equation}\label{dualaveraged}
                   \liminf_i\mathbb E q^{(2j)}(-X_i)\ge0 .
\end{equation}

\emph{An endpoint violating the inequality.} Set $p_L(s)=2+(s/L)^{2e}-(s/L)^{2j}$ for $L\ge1$. This polynomial
is at least one on $\R$. Its averaged derivative satisfies
\[
 \mathbb E p_L^{(2j)}(-X_i)
 \le \frac{(2e)!\,\mathbb E |X_i|^{2e-2j}}{(2e-2j)!L^{2e}}
      -\frac{(2j)!}{L^{2j}} .
\]
The moment bound depends only on $K$, so the positive term is
$O_K(L^{-2e})$, while the negative term is $-(2j)!L^{-2j}$ and $j<e$.
Thus a single sufficiently large $L$ makes the right side strictly
negative, bounded away from zero for this fixed $L$, on all sufficiently
late angles of every path. Fix such an $L$. The endpoint defined by \eqref{exampleintegral} with $p=p_L$ has maximal orbit degree $2e$.

The ratio $p_L(s+1)/p_L(s)$ is positive, continuous and tends to one
at both ends. More precisely, put $P(t)=2+t^{2e}-t^{2j}\ge1$.
The logarithmic derivative $P'/P$ is bounded on $\R$ (it tends to
zero at both ends). Thus $|\log(p_L(s+1)/p_L(s))|\le C/L$ uniformly
in $s$. By enlarging $L$ if necessary one may arrange the slope
comparisons in any fixed interval with $0<a<r<b$. Integer translation
and the positive integral in~\eqref{exampleintegral} then give
\eqref{bounds} for all secants on $\R$.
On a subinterval of a fundamental cell of index zero the secant
polynomial is a positive multiple of $p_L$. It violates
\eqref{dualaveraged} on every sequence. The endpoint passes the origin test on $\R$ but is unattainable along every sequence. This excludes (3) and completes the proof.
\end{proof}

In the algebraic formulation~\eqref{cheb},
order $2e$ and strict positivity off the origin are equivalent to
$F(X)=(1-X)^e R(X)$ with $R>0$ on $[-1,1]$.

\begin{corollary}\label{profileextension}
Suppose the primitive set $K$ contains $gL=\{gk:k\in L\}$ for some
positive integer $g$ and some primitive frequency set $L$ with a strict
profile of order $2e$. Then $K$ has a strict profile of the same order.
In particular, a pair of distinct frequencies one of which divides the
other suffices for a strict profile of order four.
\end{corollary}
\begin{proof}
Take an even strict profile $H$ on $L$. The only zeros of $H(gt)$ are the
multiples of $2\pi/g$. Since $K$ is primitive, the function
$S(t)=\sum_{k\in K}(1-\cos kt)$ is positive at every nonzero such point
modulo $2\pi$. Subtract a linear combination of $e-1$ functions
$1-\cos(gkt)$ with distinct $k\in L$ so that the derivatives of $S$ of
orders $2,4,\ldots,2e-2$ are cancelled. There are enough frequencies
because $e\le |L|$, and the coefficient matrix is a Vandermonde matrix
times invertible diagonal matrices. For $e=1$ the combination is empty.
The resulting $B$ vanishes to order at least $2e$ at zero and agrees
with $S$ at the multiples of $2\pi/g$. As in the preceding proof,
$H(gt)+\varepsilon B(t)$ is a strict profile of order $2e$ for small
positive $\varepsilon$. For the last assertion take $L=\{1,k\}$,
$k\ge2$, and use the order-four profile from Section~\ref{five}.
\end{proof}

\subsection{A missing harmonic and a forced antipodal zero}\label{oneskip}

Deleting a single harmonic can already produce the obstruction in Theorem~\ref{dualcriterion}. The deleted frequency determines the sign and zeros of the candidate of order $2d$.

\begin{theorem}\label{onemissing}
Let $M\ge3$, $1\le k<M$, $K=\{1,\ldots,M\}\setminus\{k\}$ and
$d=M-1$. If $2k^2>M$, the maximal contact order is $2d$ and a strict
profile of that order exists. If $2k^2<M$, the maximal contact order is
less than $2d$.
At $M=2k^2$ the maximal contact order is $2d$, and the unique even
profile of that order up to a positive factor is
\[
                    H(t)=(1-\cos t)^d(1+\cos t).
\]
In this critical case it has a double zero at $\pi$, and every lower positive even contact order
admits a strict profile. Also in this critical case, at degree $2d$ the origin test and its slope inequalities can
both hold on $\R$ for a globally bi-Lipschitz endpoint which is
unattainable along every path. One such endpoint has cell density
$2+(s/L)^{2d}-(s/L)^{2d-2}$ for all sufficiently large fixed $L$.
\end{theorem}
\begin{proof}
Put $x=1-\cos t$. The Fourier coefficient at $k$ of $x^n$ is
$(-1)^k 2^{-n}\binom{2n}{n-k}$ for $0\le k\le n$, by expanding
$2^{-n}(1-e^{it})^n(1-e^{-it})^n$. Every even trigonometric
polynomial of degree at most $M$ and order at least $2d$ at zero is
$x^d(a+b x)$. The vanishing Fourier coefficient at $k$ thus specifies the even candidate up to scale: the ratio of the coefficients at $k$ of $x^M$ and $x^{M-1}$ is $\tfrac12\binom{2M}{M-k}/\binom{2M-2}{M-1-k}=M(2M-1)/(M^2-k^2)$. Normalizing the sign near zero gives
\[
  x^d(\lambda-x),\qquad
  \lambda=\frac{M(2M-1)}{M^2-k^2},\qquad
  \lambda-2=\frac{2k^2-M}{M^2-k^2}.
\]
Since $0\le x\le2$, this proves the trichotomy. In particular, the
coefficient of frequency $k$ in $x^{M-1}(2-x)$ vanishes precisely when
$2k^2=M$: this follows from the ratio above, or from the degree-two
binary Krawtchouk value $((2M-2(M-k))^2-2M)/2$ at $M-k$
for length $2M$. Symmetrization
preserves both the positive leading coefficient and strict positivity
off zero, if present. No profile has order greater than $2d$ by the
derivative Vandermonde. At equality $H$ vanishes only at zero and
$\pi$ modulo $2\pi$, with $H''(\pi)>0$. Thus $H+\varepsilon H''$
is positive at $\pi$ and has order $2d-2$ at zero for all sufficiently
small $\varepsilon>0$. The neighborhood and compactness argument in
Theorem~\ref{contact} shows that this profile is strict. Its further
successive order reductions preserve strict positivity.

In~\eqref{dualoperator} the measure is now the unit mass at $\pi$,
the only nonzero zero modulo $2\pi$. We have
$H(t)=2^{1-d}t^{2d}+O(t^{2d+2})$ and
$H(\pi+t)=2^{d-1}t^2+O(t^4)$. Comparing the first nonzero terms in
\eqref{dualoperator} gives $j=d-1$ and
$b_{d-1}=2^{2d-1}/(2d)!$. The last assertion follows from the
construction in Theorem~\ref{dualcriterion}.
\end{proof}

If $2k^2<M$, the contact index can be strictly smaller than $d-1$. The algebraic feasibility test~\eqref{cheb} still determines the exact value of $h(K)$ for every $M,k$. For example, take $M=5,k=1$, so $K=\{2,3,4,5\}$ and $d=4$. A nonnegative even profile of order at least six would be $x^3 R(x)$ with $\deg R\le2$ and $R\ge0$ on $[0,2]$. The missing Fourier coefficient, divided by the coefficient at frequency one of $x^3$, is the linear functional on $R$ with moments $1,28/15,7/2$ on $1,x,x^2$. These follow from the same binomial formula (reproduced by \texttt{check\_missing.py} in the supplementary material) and are also the moments of the probability measure
\[
 \frac{1}{225}\delta_0+\frac{224}{225}\delta_{15/8}.
\]
Its integral against a nonzero nonnegative quadratic cannot vanish: vanishing would force a zero at $0$ and a double zero at the interior point $15/8$. Thus order six or higher is impossible. Corollary~\ref{profileextension}, using $\{2,4\}$, supplies a strict profile of order four, so here $h(K)=2<d-1$. Thus the subcritical contact index can drop by more than one.

Section~\ref{sec:secondary} describes the extra derivative condition at
the antipodal zero and gives examples distinguishing two rational paths.
\section{Arithmetic at all zeros in the full-contact case}\label{sec:secondary}
Suppose that \(h(K)=d\). There is then a unique normalized even profile
\(H(t)=t^{2d}+O(t^{2d+2})\) in \(\mathcal V_K\), and it is nonnegative. In fact uniqueness holds without imposing evenness: matching the Taylor coefficients through degree $2d$ at zero determines the member of $\mathcal V_K$ by the derivative Vandermonde matrix. Reflection preserves these jets, so the normalized member is even. The same Vandermonde argument at any other phase bounds the order of every zero by $2d$; nonnegativity makes each order even. There are only finitely many zeros modulo $2\pi$.
The locations and multiplicities of the zeros of $H$ determine the attainability criterion below.

Choose a representative $z$ of each zero modulo $2\pi$, including zero itself. The following local time sets use the same sample set $S_\theta$ and are independent of the representative $z$. For the prescribed sequence define \(D_z\) to consist of all finite limits \(s=\lim_{j\to\infty}s_{i_j}\), over all strictly increasing subsequences \((i_j)\), for which \(z+\theta_{i_j}s_{i_j}\) belongs modulo \(2\pi\) to the closed phase sample at angle \(\theta_{i_j}\). At irrational ratios every real $s_i$ is allowed. At a reduced ratio
$p_i/q_i$, the condition is $z+\theta_i s\in (2\pi/q_i)\Z$ modulo
$2\pi$. Solving for $s$ gives the permitted set
\begin{equation}\label{translatedgrid}
           p_i^{-1}\big(\Z-q_i z/(2\pi)\big).
\end{equation}
In particular $D_0=D$, but the translation in~\eqref{translatedgrid} can distinguish paths having the same $D$.

When $D=\R$, every $D_z=\R$. Otherwise the path is eventually rational with bounded numerators. For each recurring numerator $p$ let $A_{p,z}\subset\R/\Z$ be the nonempty compact set of cluster values of $q_i z/(2\pi)$ along the indices with $p_i=p$. Then
\[
 D_z=\bigcup_{p\in S}\ \,\bigcup_{\alpha\in A_{p,z}}p^{-1}(\Z-\alpha).
\]
The lattice does not depend on the representative of $\alpha$. To prove the formula, a convergent sequence of permitted times has a subsequence with fixed $p$; reducing $q_i z/(2\pi)$ modulo one and taking a further subsequence gives a cluster value and, in local representatives, a fixed integer in the translated lattice. Conversely every cluster value gives such a convergent sequence for each lattice point, by~\eqref{translatedgrid}. The finite union over $p$ of these closed periodic sets is closed, nonempty and invariant under integer translation. These properties also hold for $D_z=\R$. The cluster sets in this formula also apply when $z/(2\pi)$ is irrational.

\begin{theorem}\label{multizero}
Let \(K\) be primitive with \(h(K)=d\). An increasing endpoint homeomorphism satisfying \(P_0[f]=0\) is attainable on the given sequence if and only if, at each zero \(z\) of order \(2l\) of \(H\), every secant \(Q=Q_{x,y}\) satisfies
\[
                  Q^{(2d-2l)}\ge0\qquad\text{on }D_z.
\]
The approximants can be taken individually globally bi-Lipschitz. For prescribed slopes \(0<a\le r\le b<\infty\), the same tests are required also of \(r\E Q-aQ\) and \(bQ-r\E Q\), where \((\E Q)(s)=Q(s+1)\). Together these conditions suffice. A derivative whose order exceeds the polynomial degree is interpreted as zero, so the test also covers every lower orbit degree and the dilation.
\end{theorem}
\begin{proof}
\emph{Local limit and necessity.} Put \(j=2d\) and use the phase functions \(V_i\) with Taylor coefficients through degree \(j\) equal to those of \(t^i\), so \(V_j=H\). For \(0\le k\le j\), the functions \(H,H',\ldots,H^{(k)}\) span the subspace generated by \(V_j,\ldots,V_{j-k}\). Indeed their first nonzero Taylor coefficients occur at the distinct degrees \(j,j-1,\ldots,j-k\), respectively. In particular
\[
 V_{j-k}=\frac{(j-k)!}{j!}H^{(k)}+
                     \text{a linear combination of }H,\ldots,H^{(k-1)}.
\]
For \(k=0\) the combination is empty. At a zero \(z\) with
\(H(z+t)=a_z t^{2l}+O(t^{2l+1})\), \(a_z>0\), this gives, for \(0\le k\le2l\),
\[
 V_{j-k}(z+t)=
 \frac{(j-k)!}{j!}\frac{(2l)!}{(2l-k)!}a_z t^{2l-k}
       +O(|t|^{2l-k+1}).
\]
Take a real polynomial $q$ of degree at most $j=2d$ and
$A_i\in\mathcal V_K$ whose node values converge to $v(q)$. In the basis \(\theta_i^{-a}V_a\) its coefficients converge to the coefficients of \(q\), by fixed-node interpolation. Writing \(\nu=j-2l\) for the derivative order, we obtain
\begin{equation}\label{secondaryblowup}
 \theta_i^{\nu} A_i(z+\theta_i s)\longrightarrow
       a_z\frac{(2l)!}{j!} q^{(\nu)}(s)
\end{equation}
uniformly on bounded sets. Indeed, writing \(c_{i,a}\) for the coefficients of the interpolant in the scaled basis, its term of index \(j-k\) after scaling is \(c_{i,j-k}\theta_i^{k-2l}V_{j-k}(z+\theta_i s)\). For \(k\le2l\) the remainder is \(O(\theta_i)\) on every bounded \(s\)-interval, while for \(k>2l\) boundedness of \(V_{j-k}\) gives \(O(\theta_i^{k-2l})\). Writing $c_a=[s^a]q$, the monomial $c_{j-k}s^{j-k}$ contributes
$c_{j-k}(j-k)!s^{2l-k}/(2l-k)!$ to $q^{(\nu)}$ when $k\le2l$,
and zero otherwise. This gives the common factor
$a_z(2l)!/j!$ in~\eqref{secondaryblowup}. No rate of convergence of the node vectors is needed.

Applying this formula at each limiting sample proves necessity, first for a secant of exact maps and then for its two slope comparisons. For the latter, their nodes converge to those of the comparison polynomials, because advancing the interpolant by one time unit advances its normalized orbit difference from time \(n\) to time \(n+1\).

\emph{Sufficiency under strict inequalities.} Suppose that \(q\) has positive coefficient at degree \(j\), and that \(q^{(j-2l)}>0\) throughout \(D_z\) at every zero. Any sequence of interpolants whose nodes converge to \(v(q)\) is positive at all samples eventually. Otherwise pass to a subsequence of nonpositive sample values whose phases converge to $t_*$. After a further restriction we distinguish three cases.

\emph{Away from the zeros.}  \(\theta_i^j A_i\to [s^j]q\,H\) uniformly, so the sample is eventually positive.

\emph{Bounded rescaled time at a zero.} At a zero $z=t_*$, choose local representatives \(z+t_i\) of the sampled
phases, where \(t_i\to0\). If \(t_i/\theta_i\) stays bounded on a
subsequence, pass to a convergent further subsequence. Its cluster
value belongs to \(D_z\) by definition, even if the translated grids
are not eventually contained in \(D_z\). Equation~\eqref{secondaryblowup} and the strict derivative test make the scaled sample eventually positive.

\emph{Intermediate scale.} In the remaining case, pass to a subsequence with $|t_i|/\theta_i\to\infty$. The leading term in \(\theta_i^j A_i(z+t_i)\) is asymptotic to \([s^j]q\,a_z t_i^{2l}\). For \(1\le k\le 2l\) each other contribution divided by \(|t_i|^{2l}\) is \(O((\theta_i/|t_i|)^k)\). Terms with \(k>2l\) are \(O(\theta_i^k/|t_i|^{2l})=O(\theta_i^{k-2l}(\theta_i/|t_i|)^{2l})\). The remaining terms are therefore negligible relative to the positive leading term.

\emph{Passage to weak inequalities.} Let \(R(s)=(B^2+s^2)^d\). For \(0\le h\le d\), write \(R^{(2h)}(s)=B^{2d-2h}S_h(s/B)\), where \(S_h(x)=((1+x^2)^d)^{(2h)}\) has nonnegative even coefficients and positive constant term. Hence \(S_h>0\); its logarithmic derivative is bounded (it tends to zero at both ends, and is identically zero for \(h=d\)). With the maximum of these finitely many bounds, \(e^{-C_d/B}\le R^{(2h)}(s+1)/R^{(2h)}(s)\le e^{C_d/B}\). For \(a<r<b\), choose \(B\) so that \(r e^{-C_d/B}>a\) and \(r e^{C_d/B}<b\). Since differentiation commutes with translation, all the required even derivatives of \(r\E R-aR\) and \(bR-r\E R\) are strictly positive.

Fix a secant $Q$ and interpolate the nodes of $Q+\varepsilon R$.
This perturbation makes each weak derivative test strict, including the
ones for the two slope comparisons. We first take the angle limit with
$\varepsilon>0$ fixed, and then let $\varepsilon$ tend to zero. The nodes of the shifted interpolant converge to those of \(\E(Q+\varepsilon R)\) by the scaled basis estimate. Thus the preceding strict test applies separately to the interpolant and both comparisons. The top coefficient of $Q+\varepsilon R$ is
$c=[s^j]Q+\varepsilon>0$, since $Q$ is positive at the integer
times. The top coefficients of its two comparison polynomials are
$(r-a)c$ and $(b-r)c$, both positive when $a<r<b$.
This remains valid when $Q$ has degree less than $j$. Without slopes only the first is needed. We obtain \(\limsup_i\dist(v(Q),C_{\theta_i})\le\varepsilon |v(R)|\). Let $\varepsilon\downarrow0$. The cone criterion now holds for every secant, with the prescribed slope comparisons if imposed. At this stage only the distance of each secant vector to the sampled cone
has been estimated; no approximating map has yet been chosen. Theorem~\ref{conetest}
converts these pointwise cone conditions into one approximating family by
the common projection and integration construction. Thus the perturbation
parameter need not be chosen uniformly over all secants. Equality of \(a\) or \(b\) with \(r\) forces the dilation by Section~\ref{capsection}.
\end{proof}

\paragraph{An endpoint excluded on every path.}
Suppose a primitive full-contact spectrum has a secondary zero.
Every zero other than zero modulo $2\pi$ has order strictly less than $j=2d$. Indeed, if $H$ had order $j$ at $z$, the normalized jet uniqueness would give $H(z+t)=cH(t)$ with $c>0$. Equality of the positive circle means forces $c=1$. Every frequency in $K$ occurs in $H$: otherwise the derivative Vandermonde bound for the smaller support would forbid order $2d$. Thus $e^{ikz}=1$ for all $k\in K$, and primitivity forces $z=0$ modulo $2\pi$.

In particular, for a secondary zero of order $2l$ put $\nu=j-2l>0$.
The polynomial $p_L(s)=2+(s/L)^j-(s/L)^\nu$ is at least one on $\R$, and
\[
 p_L^{(\nu)}(s)=\nu!L^{-\nu}
   \left[\binom{j}{\nu}(s/L)^{j-\nu}-1\right].
\]
If $L>\frac12\binom{j}{\nu}^{1/(j-\nu)}$, this derivative is strictly negative on $[-1/2,1/2]$. The nonempty integer-translation-invariant set $D_z$ meets that interval on every path. The cell construction~\eqref{exampleintegral} thus gives a single globally bi-Lipschitz endpoint of degree $j$ that passes the origin test and both comparisons in~\eqref{bounds} on
$\R$ for some common slope interval $0<a<r<b<\infty$, but is unattainable on every path by Theorem~\ref{multizero}. This proves the full-contact obstruction of Theorem~\ref{dualcriterion} directly, without its averaged derivative inequality. 

\subsection{Finite residue data when the zero locations are rational}
If all zeros of a full-contact profile are rational multiples of $2\pi$, formula~\eqref{translatedgrid} expresses the local time sets in terms of finitely many recurring residue pairs.
\begin{corollary}\label{residuesignature}
Suppose \(h(K)=d\), and write every zero of \(H\) modulo \(2\pi\) as
\(z_\nu=2\pi a_\nu/b_\nu\), with \(a_\nu,b_\nu\) coprime integers and \(b_\nu>0\). Put \(B=\mathop{\rm lcm}_\nu b_\nu\). On an eventually rational path with bounded reduced numerators, let
\[
 \Sigma=\{(p,c):p_i=p,\ q_i\equiv c\pmod B
                         \text{ for infinitely many }i\}.
\]
This is a nonempty finite set, and
\begin{equation}\label{residuesets}
 D_{z_\nu}=\bigcup_{(p,c)\in\Sigma}
       p^{-1}\big(\Z-a_\nu c/b_\nu\big).
\end{equation}
Consequently two such paths with the same \(\Sigma\) have the same attainable endpoints and, for each endpoint, the same feasible closed slope intervals. If \(D=\R\), all the sets \(D_{z_\nu}\) are instead \(\R\).
\end{corollary}
\begin{proof}
There are only finitely many numerator--residue pairs, so a finite prefix removes every pair occurring only finitely often. For a remaining pair \((p,c)\), formula~\eqref{translatedgrid} is exactly the corresponding lattice in~\eqref{residuesets}: replacing \(q_i\) by \(c\) changes \(a_\nu q_i/b_\nu\) by an integer. Every point of a recurring lattice therefore occurs along an infinite subsequence. Conversely every convergent sequence of permitted times has a subsequence with one fixed pair; its limit belongs to that closed lattice. This proves the formula. Apply Theorem~\ref{multizero} to the endpoint secants and, when required, the two slope comparison polynomials. Independently of the bounded-numerator hypothesis of this corollary, the assertion for \(D=\R\) follows from the definition of \(D_z\): irrational samples permit all real times, and a subsequence with unbounded reduced numerators has local grid spacing tending to zero.
\end{proof}

The attainable class is determined by $\Sigma$, which need not be unique.
For a consecutive spectrum, recurring numerators $\{2\}$ and $\{1,2\}$
both give $D=2^{-1}\Z$ and there are no secondary zeros. For a general
full-contact spectrum, the derivative tests define precisely the cone
$\mathcal P_\Theta$ of Section~\ref{general}: necessity is~\eqref{secondaryblowup},
and sufficiency is the scalar perturbation argument in the proof of
Theorem~\ref{multizero}. At boundary slope intervals only nonnegative
constants pass the origin tests and they belong to every sampled cone.
Thus two classes coincide exactly when these polynomial cones coincide,
with the same slope convention.

The following elementary test reduces positivity of a fixed polynomial on a lattice to finitely many evaluations.
\begin{lemma}\label{latticeminima}
Let \(L=h(\Z-\alpha)\), \(h>0\), and let \(R\) be a real polynomial. A constant polynomial is nonnegative on \(L\) exactly when its constant value is nonnegative. A nonconstant polynomial is nonnegative on \(L\) exactly when it has even degree and positive leading coefficient and has nonnegative values at the two lattice points bracketing each real zero of \(R'\). If a critical point lies in \(L\), the two points coincide. With algebraic coefficients and algebraic \(h,\alpha\), this is a finite exact test.
\end{lemma}
\begin{proof}
The two tails of \(L\) require even degree and positive leading coefficient. Under this condition \(R\) tends to positive infinity at both ends. Between consecutive critical points it is monotone, so the least value among lattice points in that interval occurs at the point nearest one of its endpoints. The same statement holds in the two unbounded intervals, with the finite endpoint giving the possible minimum. These points are among the lattice points bracketing the critical points; intervals containing no lattice point contribute nothing. This proves sufficiency and necessity. For algebraic input, real root isolation and sign determination (see \cite[Sections~10.2--10.3]{BPR}) give the final assertion: each real critical point and its rescaled coordinate $s/h+\alpha$ (for the critical point $s$) are algebraic, and comparison with integers locates the two bracketing lattice points exactly, including equality. 
\end{proof}

\subsection{Two paths with the same test at the origin}
For every spectrum with $M=2k^2$ in Theorem~\ref{onemissing}, the normalized
full-contact profile has zeros exactly at zero and $\pi$ modulo $2\pi$. Thus Theorem~\ref{multizero} adds just the condition \(Q^{(2d-2)}\ge0\) on \(D_\pi\) to \eqref{positivity}. For even denominators the local lattice at \(\pi\) is \(p^{-1}\Z\), and for odd denominators it is \(p^{-1}(\Z+\tfrac12)\). In particular the two paths
\[
                \theta_n=2\pi/(2n),\qquad \theta'_n=2\pi/(2n+1)
\]
both have \(D=\Z\), yet their endpoint classes are incomparable.
Indeed put \(j=2d\) and take the cell polynomial
\[
          p_c(s)=2+(s-c)^j-(s-c)^{j-2},\qquad c=0\ \text{or}\ 1/2.
\]
This is everywhere positive. Its derivative of order $j-2$, divided by $(j-2)!$, is $\binom{j}{2}(s-c)^2-1$. The derivative is negative at $s=c$ and positive whenever $|s-c|\ge1/2$,
since the first allowed critical case has $j=14$. Thus for $c=0$ the odd-denominator path (lattice $\Z+1/2$) passes and
the even-denominator path (lattice $\Z$) fails; for $c=1/2$ the roles
are reversed. The cell identity~\eqref{exampleintegral} transfers these tests to all secants and detects failure on a single cell. Both endpoints are globally bi-Lipschitz by the cell construction in
Section~\ref{examples}; the comparison is made without prescribed common
slopes.

For $M=8$ and $k=2$, the first case of $M=2k^2$ allowed by
Theorem~\ref{onemissing}, the spectrum is $K=\{1,3,4,5,6,7,8\}$
and $j=14$. The normalized twelfth derivative of $p_c$ equals $-1$
at $c$ and $87/4$ at distance $1/2$. In contrast to these two
path-dependent examples, the polynomial $p_L$ above yields exclusion
on every path for large $L$. At lower degree, $p(s)=1+s^2$ yields an
endpoint attainable on every path, since $p^{(12)}=0$ and $p>0$ on
$\R$.
\section{Compensation between secondary zeros}\label{sec:subcritical}
At full contact, each secondary zero imposes a separate sign condition
(Theorem~\ref{multizero}). Adding one frequency can allow a negative value
at one zero to be compensated by positive values at others. We determine
the resulting inequalities for the following class of spectra.

Let $T$ be a finite primitive set of $d_0$ positive integers and put
$j=2d_0$. Assume that $\mathcal V_T$ contains a nonnegative $H_0$
with a zero of order $j$ at zero and just one other zero on the circle,
at $\pi$, of order $2l<j$. Normalize $H_0$ to have leading Taylor
coefficient one at zero. Write $\nu=j-2l$. Fix integers $g\ge3$ and
$m\ge1$ with $\gcd(g,m)=1$. Set $K=gT\cup\{m\}$ and
$H(t)=g^{-j}H_0(gt)$, and write
\[
 Y=\{2\pi a/g:a=0,\ldots,g-1\},\qquad
 Z=\{(2a+1)\pi/g:a=0,\ldots,g-1\}.
\]
Thus $|K|=d_0+1$. The zeros of $H$ have order $j$ on $Y$ and order $2l$
on $Z$. Let $P$ be the polynomial of degree at most $d_0$ interpolating
$P(k^2)=(-1)^k$ for $k\in T\cup\{0\}$. For $e(t)=(\cos mt,\sin mt)$ set
\begin{equation}\label{polygonhyp}
 \rho=P((m/g)^2),\qquad
 (\rho,0)\in\operatorname{int}\operatorname{conv}\{e(z):z\in Z\}.
\end{equation}
The convex hull here is a regular $g$-gon. The interior is taken in
$\R^2$. In the remainder of this section we assume~\eqref{polygonhyp}.

\begin{lemma}\label{liftcontact}
The maximal contact order for $K$ is $j=2(|K|-1)$. Every profile of this
order is a positive multiple of $H$. The strict profiles have precisely
the possible orders $2,4,\ldots,\nu$.
\end{lemma}
\begin{proof}
On $\mathcal V_T$, translation by $\pi$ acts as $P(-\partial_t^2)$,
as one sees on the Fourier basis. If $P$ has degree $h$, the lowest
nonzero Taylor term of $P(-\partial_t^2)H_0$ at zero has degree $j-2h$.
The translate $H_0(\pi+t)$ has order $2l$, so $2h=\nu$.

By~\eqref{polygonhyp} there are positive weights on every point of $Z$,
summing to one, with weighted mean $(\rho,0)$ for the vectors $e(z)$.
Indeed, one may first assign a sufficiently small equal mass to all
vertices and represent the remaining barycenter in the polygon. Denote
the resulting probability measure by $\mu$. For $k\in T$ we have
$\exp(igkz)=(-1)^k$ at every $z\in Z$. The Fourier moments at $\pm m$
are both $\rho$. It follows that
\begin{equation}\label{liftdual}
 \int A(t+z)\,d\mu(z)=P(-g^{-2}\partial_t^2)A(t)
 \qquad(A\in\mathcal V_K).
\end{equation}
If a nonnegative profile has order at least $j$, its derivatives through
order $\nu<j$ vanish at zero. Equation~\eqref{liftdual} then forces the
profile to vanish on $Z$. Write the profile as $B(t)+w\cdot e(t)$ with
$B\in\mathcal V_{gT}$ and $w\in\R^2$. The values of $B$ agree on $Z$,
so the linear functional $w\cdot e(z)$ is constant on the vertices of
a polygon with nonempty interior. Hence $w=0$. The Taylor Vandermonde
in the $(j+1)$-dimensional space $\mathcal V_{gT}$ gives the order bound
$j$ and uniqueness up to scale. The profile $H$ attains the bound.

For the strict contact orders, any profile of order greater than $\nu$
vanishes on $Z$ by~\eqref{liftdual}, since the differential operator on
the right has order $\nu$ and every weight of $\mu$ is positive.
It therefore cannot be strict. Conversely, start with $H_0$ on the
base spectrum $T$. Apply the operation $F\mapsto F+\delta F''$ from
Theorem~\ref{contact} a total of $l$ times, each time with a sufficiently
small positive $\delta$. At a zero of positive even order $h$, this
reduces its order to $h-2$, or removes the zero if $h=2$.
In small punctured neighborhoods of the zeros, $F''>0$; on their
complement $F$ has a positive minimum. Thus no new zeros appear.
The resulting profile has order $j-2l=\nu$ at zero and is positive
at every other point of the circle. Further order reductions give
strict profiles of each lower positive even order on $T$.
Since $K$ is primitive and contains $gT$, Corollary~\ref{profileextension}
lifts all these strict profiles to $K$.
\end{proof}

Together with Theorems~\ref{contact} and~\ref{dualcriterion}, the lemma
identifies the exact threshold for the sufficiency of the origin test.
For maximal orbit degree at most $\nu$, the origin test suffices on
every path, including the slope comparisons when imposed. For every
even degree $2e$ with $\nu<2e\le j$, there exists an endpoint of degree
$2e$ that passes the origin test on $\R$ but is unattainable on every
path. The counterexample can also satisfy the comparisons for any
fixed $0<a<r<b$. No endpoint of degree greater than $j$ is attainable.

For a secant $Q$ let $\mathcal R$ consist of $Q$ with weight $\gamma_Q=1$.
For recovery with slopes in $[a,b]$, where $0<a<r<b$, also include
$r\E Q-aQ$ and $bQ-r\E Q$ with weights $r-a$ and $b-r$, respectively.
Weights are attached to these entries even if their polynomials coincide.
Write $J(R)=R^{(\nu)}/\nu!$. When $D\ne\R$, take each recurring pair
$(p,c)$ of reduced numerator and denominator residue modulo $2g$.
For that pair and every $x\in Y\cup Z$ the exact local lattice is
\[
 L_x=p^{-1}(\Z-cx/(2\pi)).
\]
Changing representatives of $c$ or of $x$ preserves this set.
Index the following data by $X=(Y\setminus\{0\})\cup Z$:
\begin{equation}\label{heights}
\begin{array}{lll}
 n_x=e(x)-(1,0), & M_x=0, & x\in Y\setminus\{0\},\\[2pt]
 n_x=e(x)-(\rho,0), &
 M_x=\displaystyle\min_{R\in\mathcal R}\min_{s\in L_x}
                     J(R)(s)/\gamma_R, & x\in Z.
\end{array}
\end{equation}
All $n_x$ are nonzero by coprimality and~\eqref{polygonhyp}. Whenever
the origin tests $R\ge0$ on $L_0$ hold, the minima exist. Indeed such an
$R$ is constant or has even degree and positive leading coefficient.
Since $\nu$ is even, the same alternatives apply to $J(R)$, including
the zero polynomial. Lemma~\ref{latticeminima} locates the minima.

\begin{theorem}[Compensation at secondary zeros]\label{liftclassification}
Under the hypotheses above, an endpoint is attainable on a prescribed
sequence precisely when its maximal orbit degree is at most $j$ and the
following conditions hold for every secant.
\begin{enumerate}
\item For $D=\R$, require $R\ge0$ and $J(R)\ge0$ on $\R$ for every
$R\in\mathcal R$.
\item For $D\ne\R$, require, for every recurring $(p,c)$, that each $R$
be nonnegative on $L_0$ and that the numbers in~\eqref{heights}
satisfy the following inequalities, with $[v,w]=\det(v,w)$.
For every pair $x,y$ whose vectors point in opposite directions, require
\[
 |n_y| M_x+|n_x| M_y\ge0.
\]
For every triple $x,y,z$ for which the determinants
$[n_y,n_z],[n_z,n_x],[n_x,n_y]$ are all strictly positive or all
strictly negative, require
\begin{equation}\label{triangleineq}
 |[n_y,n_z]|M_x+|[n_z,n_x]|M_y+|[n_x,n_y]|M_z\ge0.
\end{equation}
\end{enumerate}
The result gives individually globally bi-Lipschitz approximants.
With the two slope comparisons included, it characterizes recovery in
the prescribed common interval. The boundary and empty cases for slope
intervals are those of Theorem~\ref{contact}.
\end{theorem}

\begin{proof}
Lemma~\ref{liftcontact} and Theorem~\ref{contact} give the degree bound.
We identify the limiting cone for the node vector of a polynomial $Q$
of degree at most $j$. Theorem~\ref{conetest} then gives simultaneous
recovery of the secants by a single map at each angle.

\emph{The two additional Fourier coefficients.}
Let $I$ interpolate the Taylor coefficients of orders $0,\ldots,j$ at
zero in $\mathcal V_{gT}$ and put $W=e-Ie$ componentwise. Thus
$W(t)=O(|t|^{j+1})$ near zero. At $y\in Y$, $Ie(y)=e(0)$. At $z\in Z$
the components of $Ie$ have the same values for all $z$ by periodicity.
Applying~\eqref{liftdual} at zero to $W$ gives $Ie(z)=(\rho,0)$.
Consequently $W(x)=n_x$ on $X$.

Suppose that $A_i\in\mathcal V_K$ have nodes at $0,\theta_i,\ldots,
2|K|\theta_i$ converging to $v(Q)$. With $U_k$ the Taylor basis in
$\mathcal V_{gT}$, write
\[
 A_i=B_i+w_i\cdot W,\qquad B_i=IA_i=\sum_{k=0}^j b_{ik}\theta_i^{-k}U_k .
\]
The basis in the larger space from Section~\ref{nec} gives
$b_{ik}=\theta_i^k A_i^{(k)}(0)/k!\to[s^k]Q$. Thus
$B_i(y+\theta_i s)=B_i(\theta_i s)\to Q(s)$ for $y\in Y$.
For $z\in Z$, write $H(z+t)=a_*t^{2l}+O(t^{2l+1})$. The coefficient
$a_*>0$ is the same at all $z$. The Taylor identity
\eqref{secondaryblowup} in the smaller space gives
\begin{equation}\label{liftlocal}
 \theta_i^\nu B_i(z+\theta_i s)\longrightarrow\kappa J(Q)(s),\qquad
 \kappa=a_*(2l)!\,\nu!/j!>0 .
\end{equation}
Both convergences are locally uniform in $s$. The identity uses the
normalized jets in $\mathcal V_{gT}$, whose independence follows by
the same Vandermonde argument for these distinct frequencies.

\emph{Necessity.} Take $A_i$ with node vectors in the sampled cones, including both comparison inequalities when slopes are prescribed.
Near each $z\in Z$ choose a sampled phase within $\theta_i/2$, using
the sample closure for irrational ratios. The contributions of
$\theta_i^\nu B_i$ there are bounded by~\eqref{liftlocal}. The convex hull of the $n_z$ contains zero in its interior. This bounds
$\theta_i^\nu w_i$: otherwise a subsequence of their unit directions
would give a unit vector with nonnegative inner product against every
$n_z$, contradicting the interior condition.

Along a fixed recurring pair, pass to a subsequence on which
$\theta_i^\nu w_i\to\kappa w$. Testing at $x+\theta_i s$ for
$s\in L_x$ gives
\begin{equation}\label{liftineq}
 M_x+n_x\cdot w\ge0\qquad(x\in X).
\end{equation}
Indeed the scaled base contribution tends to zero at $Y\setminus\{0\}$
and to $\kappa J(Q)(s)$ at $Z$. For a slope comparison the shift
$t\mapsto t+\theta_i$ replaces $J(Q)(s)$ by $J(Q)(s+1)$ in the shifted
term, while $W$ has the same limiting value $n_x$. The correction for
each entry is therefore $\kappa\gamma_R n_x\cdot w$, with the same
$w$ throughout. The unscaled tests at zero give $R\ge0$ on $L_0$.

If $D=\R$, use an irrational subsequence or a subsequence whose reduced
numerators tend to infinity, and extract a limit for the scaled $w_i$.
Every real $s$ is a limit of permitted times at every $z$ on this
subsequence. Averaging the resulting inequalities with $\mu$ cancels
$w$ since $\int n_z\,d\mu(z)=0$. This gives $J(R)(s)\ge0$ for all $s$.
The origin tests on $\R$ follow from Section~\ref{nec}.

\emph{Elimination.} By Farkas' lemma, \eqref{liftineq} is feasible
exactly when $\sum_x\lambda_x M_x\ge0$ for every $\lambda_x\ge0$ with
$\sum_x\lambda_x n_x=0$. Normalize each nonzero relation by
$\sum_x\lambda_x=1$. A vertex of this polytope has at most three positive
entries: on a larger support the three scalar equalities admit a nonzero
homogeneous variation in both signs. A support of size two gives the
opposite-vector test. A vertex of support three has affinely independent
vectors and positive barycentric coordinates at zero. These coordinates
are proportional to the three absolute determinants in~\eqref{triangleineq}.
Conversely each listed pair or triple gives a nonnegative relation.
Linearity and compactness prove the asserted elimination.

\emph{Sufficiency.} On a fixed rational signature choose $w$ satisfying
\eqref{liftineq}. In the real-time case choose $w=0$ and test on the
whole circle. First suppose $[s^j]Q>0$ and all the origin, high-order
zero and lower-order zero inequalities are strict, with the latter
two understood before elimination. Use the candidate
\begin{equation}\label{liftcandidate}
 A_i(t)=\sum_{k=0}^j [s^k]Q\,\theta_i^{-k}U_k(t)
                         +\kappa\theta_i^{-\nu} w\cdot W(t).
\end{equation}
Its nodes converge to $v(Q)$ because $W$ vanishes through order $j$.
We verify eventual positivity on the samples, including the comparison
functions when imposed. For any alleged sequence of failures, pass to
a subsequence on which the phases converge. Away from $Y\cup Z$, the
limit after scaling by $\theta_i^j$ is $\gamma_R[s^j]Q\,H>0$.

Near $x\in Y\cup Z$ write the phase as $x+t_i$, $t_i\to0$. For bounded
$t_i/\theta_i$ take a further subsequence with a limiting time. The
local limits above give the strict test at zero, the strict sign of
$n_x\cdot w$ on $Y\setminus\{0\}$, or the strict derivative inequality
on $Z$. In the rational case the limiting time lies in the fixed closed
lattice. If $|t_i|/\theta_i\to\infty$ and $x$ has order $h$, the base
part of~\eqref{liftcandidate} is asymptotic to
$[s^j]Q\,a_x\theta_i^{-j}t_i^h$, where $a_x>0$ is the local leading
coefficient. This is the intermediate-scale estimate in the proof of
Theorem~\ref{multizero}. Its slope comparisons have the same asymptotic
multiplied by $\gamma_R$, since $(t_i+\theta_i)/t_i\to1$. At $x\in Z$
the correction divided by this magnitude is $O((\theta_i/|t_i|)^{2l})$.
At zero it is $O(\theta_i^{j-\nu}|t_i|)$, using the order of $W$.
At $x\in Y\setminus\{0\}$ the correction itself has positive leading
coefficient $\kappa\gamma_R w\cdot n_x$ at scale $\theta_i^{-\nu}$.
These estimates cover shifted phases as well and rule out a failure.

Finally take $S(s)=(B^2+s^2)^{j/2}$. For sufficiently large $B$, $S$,
$J(S)$, and their prescribed slope comparisons have positive global
lower bounds by the logarithmic derivative estimate in
Theorem~\ref{multizero}. Replace $Q$ by $Q+\varepsilon S$ and $w$ by
$w-\varepsilon\delta(1,0)$. The origin tests and leading coefficient
become strict. At $y\in Y\setminus\{0\}$ strictness follows from
$1-\cos(my)>0$. At the finitely many $z\in Z$, choose a common small
$\delta>0$ so that any loss is less than the positive lower bound gained
from the corresponding $J(S)$ test. This argument also strictly perturbs
the choice $w=0$ in the real-time case. Apply~\eqref{liftcandidate}
first with $\varepsilon>0$ fixed. Only finitely many signatures recur,
and whole-circle positivity covers any sequence when $D=\R$. The upper
limit of the distance of $v(Q)$ to the sampled cones is at most
$\varepsilon |v(S)|$. Letting $\varepsilon\downarrow0$ and applying
Theorem~\ref{conetest} proves the result.
\end{proof}

\subsection{Explicit inequalities for a threefold dilation}
Take $g=3$. Write $M_0,M_+,M_-$ for the heights at $\pi,\pi/3,-\pi/3$,
respectively, and set
\[
 \sigma=(-1)^m,\qquad \eta=\sigma\rho,\qquad
 A=1-\eta,\qquad B=\tfrac12+\eta,\qquad S=M_++M_- .
\]
The real parts of the three vertices are $\sigma,-\sigma/2,-\sigma/2$.
Thus the interior condition is $-1/2<\eta<1$ and $A,B>0$.

\begin{corollary}[Threefold dilation]\label{threefoldexplicit}
For each recurring pair $(p,c)$ modulo six, the compensation conditions in
Theorem~\ref{liftclassification} are equivalent to
\begin{equation}\label{triplecomp}
\begin{array}{ll}
m\ \text{even}:&
 M_0\ge0,\quad A M_\pm+(B+\tfrac32)M_0\ge0,\quad
 A S+2B M_0\ge0,\\[2pt]
m\ \text{odd}:&
 A S+2B M_i\ge0\quad (i=0,+,-).
\end{array}
\end{equation}
Here the minima in~\eqref{heights} include all prescribed comparisons.
\end{corollary}
\begin{proof}
Orient the two correction coordinates as
$w=(-u,\tau v)$, choosing the sign $\tau$ so that the term involving
$v$ at $\pi/3$ is $\sqrt3 v/2$. The points $\pm2\pi/3$ impose
$u\ge0$, $|v|\le\sqrt3 u$. At the three remaining zeros the constraints
are $M_0-\sigma A u\ge0$ and
$M_\pm+\sigma B u\pm\sqrt3 v/2\ge0$.
For fixed $u\ge0$ the lower and upper bounds on $v$ intersect precisely
when
\[
 M_\pm+(\tfrac32+\sigma B)u\ge0,\qquad S+2\sigma Bu\ge0.
\]
For $\sigma=1$ all three improve with $u$, and the largest allowed value
is $M_0/A$. For $\sigma=-1$ the largest allowed value is $S/(2B)$,
and $\tfrac32-B=A>0$. Substitution yields~\eqref{triplecomp}. In the
odd case adding the two inequalities indexed by $+,-$ already gives
$S\ge0$.
\end{proof}

\subsection{Path dependence and incomparable spectra}
Set $T=\{1,3,4,5,6,7,8\}$ and write $K_{g,m}=gT\cup\{m\}$.
\begin{corollary}\label{twodistinctions}
Consider attainability without prescribed slopes on paths with reduced
numerator one.
\begin{enumerate}
\item For $K_{g,2}$ and every odd $g\ge3$, some endpoint is attainable
when $q_i\equiv1\pmod{2g}$ and unattainable when $q_i\equiv0\pmod{2g}$.
Both paths have $D=\Z$.
\item On the path $q_i\equiv1\pmod6$, the spectra $K_{3,2}$ and
$K_{3,17}$ have the same limiting polynomial $(z-r)^{17}$ and incomparable
attainable classes.
\end{enumerate}
\end{corollary}
\begin{proof}
Theorem~\ref{onemissing} gives
$H_0(t)$ proportional to $(1-\cos t)^7(1+\cos t)$, so $j=14$ and
$\nu=12$. Interpolation at the eight squared frequencies gives
\[
 P(x)=1+
 \frac{2x(x-16)(x-36)(x-64)(2x^2-124x+1409)}{42567525}.
\]
For $m=2$ and every odd $g\ge3$, the vertices $e(z)$ are the $g$th
roots of unity, whose polygon cuts the real axis in $[-\cos(\pi/g),1]$.
For $0<x\le4/9$, the factorization gives
$0<1-P(x)\le |P'(0)|x$ and $4|P'(0)|<10$. Thus
$1-10/g^2<\rho=P(4/g^2)<1$, which places $\rho$ in the required
interior for every such $g$.

\emph{Fixed spectrum, different paths.}
With no prescribed slopes, take the cell polynomial
\[
 Q_g(s)=2188+s^{14}-(27/g^2)s^{12},\qquad J(Q_g)(s)=91s^2-27/g^2 .
\]
It is positive everywhere: for $s^2\le3$ the negative term has magnitude
at most $3^7$, and for $s^2\ge3$ the two leading terms have nonnegative
sum. On the path $p=1$, $q_i\equiv1\pmod{2g}$, the lattice minima at
$z=\pm\pi/g$ are $-17/(4g^2)$. At all other $z\in Z$ they are at least
$(819/4-27)/g^2$. The correction $w=(-1,0)$ in~\eqref{liftineq} adds
$\rho-\cos(2z)$ to each minimum and satisfies every constraint on $Y$.
For $g\ge5$, concavity of $\sin t$ on $[0,\pi/4]$ gives
$1-\cos(2\pi/g)=2\sin^2(\pi/g)\ge16/g^2$. The gain at $\pm\pi/g$
therefore exceeds $6/g^2$, and at the other points the loss is at most
$10/g^2$. For $g=3$, $\rho=763331/129140163>0$ and the gain at the two
negative minima is $\rho+1/2>17/36$. In all cases~\eqref{liftineq}
holds. On the path $p=1$, $q_i\equiv0\pmod{2g}$, every $L_z=\Z$,
and averaging~\eqref{liftineq} with $\mu$ would require
$J(Q_g)(0)\ge0$. Hence the two paths with $D=\Z$ give different
attainable classes for each of these infinitely many spectra.
Here and below a cell polynomial gives a globally bi-Lipschitz endpoint
by~\eqref{exampleintegral}. The limiting cone is convex, closed and
invariant under integer shifts (Section~\ref{general}), so it contains
all cell secants exactly when it contains the cell polynomial.

\emph{Fixed path, different spectra.}
For $g=3$, direct rational evaluation gives exactly
$m=2,10,14,17$ under~\eqref{polygonhyp}. It suffices to test the
positive $m<24$ coprime to three, since for $x>64$ the displayed factorization
gives $P(x)>1$. For $m=17$ one has
$\eta=765575009/1420541793\in(0,2/3)$.
Consider $m=2$ and $m=17$ on the same path $p=1$, $q_i\equiv1\pmod6$.
Both spectra have eight positive frequencies. For $Q_3$ the heights
are $M_0=79/4$ and $M_+=M_-=-17/36$. The even case holds by the
preceding calculation, whereas $S<0$ excludes the odd case. Conversely,
the positive cell polynomial
\[
 \widetilde Q(s)=2+(s-\tfrac12)^{14}-(s-\tfrac12)^{12}
\]
has $J(\widetilde Q)(s)=91(s-1/2)^2-1$, giving $M_0=-1$ and
$M_+=M_-=82/9$. This violates the even test. The odd test holds
because $A>1/3$, $B<7/6$ and $S=164/9$. The two cell polynomials give the claimed noninclusions.
\end{proof}

\subsection{A second base spectrum}\label{sec:secondbase}
The hypotheses need not come from the seven-frequency example. Take
$T'=\{1,2,\ldots,18\}\setminus\{3\}$ and $K'=3T'\cup\{2\}$.
By the critical case $M=2k^2$ of Theorem~\ref{onemissing}, the base
profile is proportional to $(1-\cos t)^{17}(1+\cos t)$, with orders
$34$ and $2$ at its two zeros. The Lagrange formula for its antipodal
interpolant gives
\[
 -\frac{181}{1000}<
 \rho=P(4/9)=\sum_{k\in T'\cup\{0\}}(-1)^k
 \prod_{h\in(T'\cup\{0\})\setminus\{k\}}
 \frac{4/9-h^2}{k^2-h^2}
 <-\frac{180}{1000}.
\]
These rational bounds are verified in \texttt{check\_subcritical.py}.
Since $-1/2<\rho<1$, condition~\eqref{polygonhyp} holds. Lemma~\ref{liftcontact}
gives maximal contact order $34$ and maximal strict contact order $32$
for this eighteen-frequency spectrum. The origin test suffices through
degree $32$; at degree $34$, Theorem~\ref{liftclassification} applies
with $J(Q)=Q^{(32)}/32!$ and Corollary~\ref{threefoldexplicit} gives the
even-frequency compensation inequalities on rational paths with bounded
numerators. This is a second instance of the same classification with a
different base spectrum and a different derivative order.
\section{Examples with a strict profile}\label{sec:consecutive-proof}
We apply the recovery criterion to spectra for which the highest-order profile can be chosen strictly positive off the origin.

\subsection{Consecutive frequencies}
\begin{corollary}\label{classification}
For $K=\{1,\ldots,d\}$ the attainable endpoints on a prescribed path are precisely the increasing homeomorphisms satisfying $P_0[f]=0$ and~\eqref{positivity}. The approximants may be chosen individually globally bi-Lipschitz. For a prescribed slope interval $[a,b]$ one must also impose~\eqref{bounds}.
\end{corollary}
\begin{proof}
The profile $(1-\cos t)^d$ belongs to $\mathcal V_K$, has order $2d$ at zero and is positive elsewhere. Apply Corollary~\ref{strictprofile}.
\end{proof}

\begin{corollary}[Ordering of attainable classes]\label{cor:phase-classes}
For a fixed consecutive spectrum, let $\mathcal F(D)$ be the attainable class with limiting time set $D$ and no prescribed slopes. Then
\[
 \mathcal F(D_1)\supseteq\mathcal F(D_2)
 \quad\Longleftrightarrow\quad D_1\subseteq D_2.
\]
The distinct classes are indexed by $\R$ and the nonempty finite antichains of positive integers under divisibility. An antichain $A$ represents $D=\bigcup_{p\in A} p^{-1}\Z$.
\end{corollary}
\begin{proof}
One implication follows from Corollary~\ref{classification}. If $s_0\in D_1\setminus D_2$, take $p(s)=(s-s_0)^2-\varepsilon$ with $0<\varepsilon<\dist(s_0,D_2)^2$. The cell construction~\eqref{exampleintegral} gives an endpoint of orbit degree two. Every secant is positive on $D_2$ by integer-translation invariance, while a fundamental-cell secant is negative at $s_0$.

For finite $S$, the inclusion $p^{-1}\Z\subseteq\bigcup_{q\in S}q^{-1}\Z$ holds exactly when some $q\in S$ is divisible by $p$, as is seen by testing $1/p$. Thus a finite union of lattices is represented uniquely by its divisibility-maximal numerators. Each finite set $S$ occurs by interleaving the reduced ratios $p/(pn+1)$ for $p\in S$. An irrational path realizes $\R$, which strictly contains every finite union.
\end{proof}

For example the classes for numerators two and three are incomparable. Their combined time set is smaller than $6^{-1}\Z$, as the cell polynomial $(s-1/6)^2-1/72$ is positive on $2^{-1}\Z\cup3^{-1}\Z$ and negative at $1/6$. When $D=\Z$, every increasing endpoint is attainable. For the cubic equation a nonconstant secant $A+Bs+Cs^2$ passes the test exactly when $C>0$ and
\[
 A-\frac{B^2}{4C}+C\,\dist\bigl(-B/(2C),D\bigr)^2\ge0.
\]
For a constant secant only its sign matters.

\paragraph{Optimal common slopes.}
Under~\eqref{positivity} and~\eqref{bounds}, a secant vanishing at $s\in D$ would vanish at every $s+n$, $n\ge0$, by the upper comparison. This contradicts $Q_{x,y}(0)=y-x>0$. The sharp finite slope bounds, when they exist with positive lower bound, are therefore the infimum and supremum of $rQ_{x,y}(s+1)/Q_{x,y}(s)$ over all $x<y$ and $s\in D$. For $D=\Z$ they are the global slope bounds of $f$.

The cell polynomial $p(s)=(s-\tfrac12)^2$ gives an endpoint attainable on every path. Its slopes $r(i+\tfrac12)^2/(i-\tfrac12)^2$, $i\in\Z$, range from $r/9$ to $9r$, the extrema occurring at $i=-1,1$. If $\tfrac12\in D$, the fundamental-cell secant vanishes there and is positive one time unit later. Hence on such a path every recovering sequence lacks a common finite upper Lipschitz bound.

\subsection{Two frequencies}\label{five}
For the corresponding trigonometric curves, see the face classification of Smilansky \cite[Theorem~1]{Smilansky} and Lee's discussion of local neighborliness \cite[Section~2.7]{Lee}.

\begin{corollary}\label{fiveT}
Let $K=\{\alpha,\beta\}$ with $1\le\alpha<\beta$ and $\gcd(\alpha,\beta)=1$. The largest attainable orbit degree is four for $\alpha=1$ and two for $\alpha\ge2$. Every even degree up to this bound occurs. Within the bound,~\eqref{positivity} characterizes attainable endpoints, with~\eqref{bounds} added for prescribed common slopes.
\end{corollary}
\begin{proof}
Vanishing of the constant and quadratic Taylor coefficients gives the even order-four candidate, up to scale, as
\[
 H(t)=\beta^2(1-\cos\alpha t)-\alpha^2(1-\cos\beta t).
\]
Its fourth Taylor coefficient is positive. For $\alpha=1$, strict positivity off zero follows from $|\sin(\beta t/2)|<\beta|\sin(t/2)|$ for $t\notin2\pi\Z$, by the geometric-sum formula. For $\alpha\ge2$, coprimality gives $H(2\pi/\alpha)<0$ and makes $(1-\cos\alpha t)+(1-\cos\beta t)$ strict of order two. Even symmetrization preserves the leading term of any nonnegative profile. Apply Theorem~\ref{contact} and Corollary~\ref{strictprofile}.
\end{proof}

\subsection{Odd-frequency blocks}
For $K=\{1,3,\ldots,2d-1\}$ the profiles of \cite[Lemma~7.2]{BLN} are
\[
 H_e(t)=\int_0^t\sin^{2e-1}u\,du,\qquad 1\le e\le d.
\]
Their Fourier support lies in $\{0\}\cup(\pm K)$. Each increases on $(0,\pi)$, decreases to zero on $(\pi,2\pi)$ and vanishes to order $2e$ at zero. Thus $h(K)=d$ and Corollary~\ref{strictprofile} gives the origin and slope tests on every path. For $d\ge2$, \cite[Lemma~7.4]{BLN} also gives an order-$(2d-2)$ profile with secondary zeros. At this order the strict profile $H_{d-1}$ still supplies recovery.

\subsection{A five-frequency spectrum of contact order eight}\label{sec:eleven-roots}
For $K=\{1,12,13,14,15\}$, Lee's order-ten candidate \cite[Section~2.7 and Appendix, p.~63]{Lee} is
\[
 H_{10}(t)=1-\tfrac{45}{44}\cos t+\tfrac{49}{99}\cos(12t)-\cos(13t)
           +\tfrac{20}{29}\cos(14t)-\tfrac{169}{1044}\cos(15t).
\]
The five even jets through order eight vanish, $H_{10}^{(10)}(0)=1073217600$, and its value at $\cos t=-3/4$ is $-112354795/752615424$. The Vandermonde matrix on the six squared frequencies, including zero, determines the even candidate up to scale. Thus even symmetrization and the negative value exclude order ten.

There is, however, a strict profile of order eight. With $T_k(\cos t)=\cos kt$, put
\[
 G_8(X)=2475-2520T_1(X)+441T_{12}(X)-616T_{13}(X)+220T_{14}(X).
\]
Appendix~\ref{app:certificate} proves $G_8=(1-X)^4R$ with $R\ge392/5$ on $[-1,1]$. Hence $G_8(\cos t)$ is strict of order eight, and $h(K)=4$. The attainable degrees on every path are $0,2,4,6,8$, with individual attainability and common slopes given by Corollary~\ref{strictprofile}.
\section{Further questions}
Theorem~\ref{liftclassification} identifies the limiting cone when a single added frequency gives two directions of correction at the same scale. In that setting the signs of pairs and triples of weighted lattice minima suffice. For spectra outside these hypotheses, Theorem~\ref{conetest} still characterizes recovery and Theorem~\ref{densephase} gives a fixed semialgebraic cone when $D=\R$. It remains to determine how several correction scales interact on rational paths with bounded numerators. The finite tests above apply to individual secants. Deciding membership from finite data for an entire map is a separate question.

\appendix
\section{The Bernstein certificate for the five-frequency example}\label{app:certificate}
Let $G_8$ be the polynomial defined in Section~\ref{sec:eleven-roots}.
To establish the strict positivity of the degree-ten polynomial \(R(X)=G_8(X)/(1-X)^4\) on \([-1,1]\), we use its Bernstein coefficients. On the eight successive intervals \([i/4,(i+1)/4]\), \(-4\le i\le3\), the respective smallest coefficients of \(R\) in the degree-ten Bernstein basis are
\[
 \tfrac{392}{5},\quad \tfrac{2779}{8},\quad 705,\quad \tfrac{9115}{8},\quad
 \tfrac{25923}{10},\quad \tfrac{42921}{8},\quad 19808,\quad \tfrac{1452997}{8}.
\]
Indeed, expand the Chebyshev recurrence \(T_{l+1}=2XT_l-T_{l-1}\), divide four times by \(1-X\), and write \(R((i+v)/4)=\sum_{l=0}^{10}a_l v^l\). The Bernstein coefficient of index \(b\) is \(\sum_{l=0}^b a_l\binom{b}{l}/\binom{10}{l}\). The degree-$n$ Bernstein basis is $\binom{n}{b}v^b(1-v)^{n-b}$, $0\le b\le n$ (here $n=10$). On $0\le v\le1$ these functions are nonnegative and sum to one, so \(R\ge392/5\) on the entire interval. Thus \(G_8(\cos t)\) has order eight and is strictly positive away from zero modulo \(2\pi\).

The scripts \texttt{check\_contact.py} and \texttt{check\_lee\_degree.py} in the supplementary material reproduce the derivative and sign certificates, including the eight separate Bernstein minima.

\section*{Computational material}
The supplementary programs (arXiv ancillary files) reproduce the rational identities, finite applications and Bernstein bounds in Sections~\ref{oneskip}, \ref{sec:subcritical}, \ref{sec:consecutive-proof} and Appendix~\ref{app:certificate}. They include exact checks of both parity cases of~\eqref{triplecomp}, of the two separating endpoints and of the second base spectrum in Section~\ref{sec:secondbase}. The general compensation criterion and the infinite family are proved in Section~\ref{sec:subcritical}. Run \texttt{python3 -I verify.py} to replay the five checks.

\begin{samepage}
\section*{Statements and Declarations}
\paragraph{Funding.}
Funding was provided by the National Natural Science Foundation of China (grant 12301040) and the Nanhu Scholars Program (grant 2021030).

\paragraph{Competing interests.}
The author declares no relevant financial or non-financial competing interests.

\paragraph{Data availability.}
No empirical datasets were used. The exact-arithmetic verification programs and instructions for reproducing the computational checks are provided as arXiv ancillary files.

\paragraph{Use of AI tools.}
OpenAI ChatGPT was used in literature searches, mathematical exploration and review, computational checking, drafting and editing text, and preparing source files. The author is responsible for independently verifying the mathematical arguments, references, computations, and final manuscript.
\end{samepage}

\end{document}